\documentclass[10pt,a4paper]{amsart}
\usepackage{verbatim}
\usepackage{tikz}
\usetikzlibrary{patterns}
\usepackage[toc]{appendix}
\usepackage[T1]{fontenc}

\usepackage{graphicx}
\usepackage{enumerate}
\usepackage{amsmath,amsfonts,amssymb}
\usepackage{color}
\def\loc{\operatorname{loc}}
\usepackage{cite}
\usepackage{ latexsym }
\definecolor{citation}{rgb}{0.11,0.67,0.84}
\definecolor{formula}{rgb}{0.1,0.2,0.6}
\definecolor{url}{rgb}{0.11,0.67,0.84}
\usepackage{pgf,tikz}
\usepackage{mathrsfs}
\usepackage{fancyhdr}
\usepackage{dutchcal}

\newcommand{\medint}{-\kern -,375cm\int}

\newcommand{\medintinrigo}{-\kern -,315cm\int}
\makeatletter
\newcommand{\linethrough}{\mathpalette\@thickbar}
\newcommand{\@thickbar}[2]{{#1\mkern0mu\vbox{
    \sbox\z@{$#1#2\mkern-0.5mu$}%
    \dimen@=\dimexpr\ht\tw@-\ht\z@+2\p@\relax 
    \hrule\@height0.5\p@ 
    \vskip\dimen@
    \box\z@}}
}
\makeatother

\newtheorem{theorem}{Theorem}
\newtheorem{lemma}{Lemma}[section]
\newtheorem{proposition}[lemma]{Proposition}
\newtheorem{corollary}[lemma]{Corollary}
\newtheorem{definition}[lemma]{Definition}
\theoremstyle{definition}
\newtheorem{remark}[lemma]{Remark}

\numberwithin{equation}{section}

\usepackage{hyperref}
\usepackage{dsfont}

\newcommand{\reqnomode}{\tagsleft@false}

\def\dx{\,{\rm d}x}
\def\dz{\,{\rm d}z}

\def\dy{\,{\rm d}y}

\def \d{\,{\rm d}}

\def\dist{\,{\rm dist}}

\allowdisplaybreaks
\makeatletter
\DeclareRobustCommand*{\bfseries}{%
  \not@math@alphabet\bfseries\mathbf
  \fontseries\bfdefault\selectfont
  \boldmath
}

\DeclareMathOperator*{\osc}{osc}

\makeatother

\newlength{\defbaselineskip}
\newcommand{\ti}[1]{\tilde{#1}}

\newcommand{\rr}{\varrho}
\newcommand{\snr}[1]{\lvert #1\rvert}
\newcommand{\nr}[1]{\lVert #1 \rVert}

\newcommand{\tx}[1]{\textnormal{\texttt{#1}}}

\def\loc{\operatorname{loc}}

\def\eqn#1$$#2$${\begin{equation}\label#1#2\end{equation}}

\newcommand{\data}{\textnormal{\texttt{data}}}

\def\Xint#1{\mathchoice
   {\XXint\displaystyle\textstyle{#1}}%
   {\XXint\textstyle\scriptstyle{#1}}%
   {\XXint\scriptstyle\scriptscriptstyle{#1}}%
   {\XXint\scriptscriptstyle\scriptscriptstyle{#1}}%
   \!\int}
\def\XXint#1#2#3{{\setbox0=\hbox{$#1{#2#3}{\int}$}
     \vcenter{\hbox{$#2#3$}}\kern-.5\wd0}}

\def\dashint{\Xint-}

\title[Sharp nonoccurrence of Lavrentiev phenomenon]{Sharp nonoccurrence of Lavrentiev phenomenon\\ in nonlocal double phase problems}

\author[De Filippis]{Cristiana De Filippis}  \address{Cristiana De Filippis\\Dipartimento SMFI, Universit\`a di Parma, Viale delle Scienze 53/a, Campus, 43124 Parma, Italy} \email{\url{cristiana.defilippis@unipr.it}}
\author[Jesus]{David Jesus}  \address{David Jesus\\Dipartimento SMFI, Universit\`a di Parma, Parco Area delle Scienze 53/a, Campus, 43124 Parma, Italy} \email{\url{davidjoao.brandligtdejesus@unipr.it}}
\author[Mingione]{Giuseppe Mingione}  \address{Giuseppe Mingione\\Dipartimento SMFI, Universit\`a di Parma, Parco Area delle Scienze 53/a, Campus, 43124 Parma, Italy} \email{\url{giuseppe.mingione@unipr.it}}
\begin{document}

\subjclass[2020]{49J45, 35R11, 46E35, 35J60\vspace{1mm}} 

\keywords{Lavrentiev phenomenon, nonlocal double phase problems, fractional Sobolev spaces\vspace{1mm}}

\thanks{{\it Acknowledgements.} This work is supported by the European Research Council, through the ERC StG project NEW, nr.~101220121.
\vspace{1mm}}

\begin{abstract}
The Lavrentiev phenomenon does not occur in nonlocal double phase problems
$$
\begin{array}{c}
\displaystyle
w\mapsto\iint_{\mathcal{C}_{\Omega}}\left(\frac{\snr{w(x)-w(y)}^{p}}{\snr{x-y}^{sp}}+a(x,y)\frac{\snr{w(x)-w(y)}^{q}}{\snr{x-y}^{tq}}\right)\frac{\dx\dy}{\snr{x-y}^{n}}
\end{array}
$$
within the sharp \cite{bal23} range
$$
\begin{array}{c}
\displaystyle
\begin{cases}
    \displaystyle
    \ tq-sp\le \alpha\quad &\mbox{if} \ \ sp\le n\vspace{1.5mm}\\
    \displaystyle
    \ tq-sp-(q-p)\dfrac{sp-n}{p-1}\le \alpha\quad &\mbox{if} \ \ sp>n.
\end{cases}
\end{array}
$$
\end{abstract}

\maketitle

\setcounter{tocdepth}{1}
\tableofcontents
\section{Introduction}
\noindent The Lavrentiev phenomenon is a classical, and at first sight rather surprising, feature of the Calculus of Variations: the infimum of a variational integral may strictly decrease when the class of competitors is enlarged, even though the original class is dense in the larger one. More precisely, let $\mathcal{F}$ be a functional defined on an admissible class $X$, and let $Y\subset X$ be a subclass of more regular maps, which is dense in $X$ with respect to the natural topology of $X$. The Lavrentiev phenomenon occurs when
\eqn{22}
$$
\inf_{w\in X} \mathcal{F}(w)<\inf_{w\in Y} \mathcal{F}(w).
$$
The first example of this kind is due to Lavrentiev himself \cite{lav27}, who exhibited one-dimensional integrals whose infimum over absolutely continuous functions is strictly smaller than the one over Lipschitz functions satisfying the same boundary conditions. A simpler example, by now a textbook one, was later found by Mani\`a \cite{man34}, who considered
$$
w\mapsto \int_{0}^{1}(w^{3}-x)^{2}(w')^{6}\dx,\qquad \quad w(0)=0,\quad w(1)=1.
$$
The minimum of this functional over $W^{1,1}(0,1)$ is zero, and it is attained by $w(x)=x^{1/3}$, while its infimum over $W^{1,\infty}(0,1)$ is strictly positive. This has nothing to do with the degeneracy of Mani\`a's integrand. Indeed, Ball \& Mizel \cite{bm85} showed that the phenomenon may occur for one-dimensional integrands that are smooth, superlinear and strictly convex with respect to the gradient variable, and that, in this situation, minimizers may even fail to satisfy the Euler-Lagrange equation. We refer to \cite{bb95} for an overview of the classical theory, and to \cite{cm24} for an elementary introduction to the subject. The occurrence of \eqref{22} has consequences at several levels. First of all, it is a clear obstruction to regularity: when \eqref{22} holds, minimizers of $\mathcal{F}$ in $X$, if any, cannot belong to $Y$. The connection also works in the opposite direction. In many situations, and especially in the nonuniformly elliptic setting, regularity of minima is obtained by first proving a priori estimates for regular solutions to suitably approximating problems, and then by passing to the limit. Such a strategy can only work if minimizers can be reached, in energy, by regular maps, that is, when \eqref{22} does not occur, see for instance \cite{elm04,dm25}. Next, \eqref{22} prevents conforming numerical approximations, whose competitors belong to $Y$, from converging to $\inf_{X}\mathcal{F}$; see \cite{bk87} for an early account, and \cite{fs18,bos22a} for the analysis of finite element methods in this situation. Finally, the phenomenon admits an interpretation in terms of relaxation \cite{bm92}, and it shows up in models coming from rather different contexts, ranging from nonlinear elasticity \cite{fhm03} to homogenization \cite{zhi86,zhi95}. In the multidimensional case the Lavrentiev phenomenon is intimately connected with nonuniform ellipticity, and in particular with integrals featuring $(p,q)$-growth conditions in the sense of Marcellini \cite{mar89,mar91}. The model example is the double phase integral
\eqn{21}
$$
w\mapsto \int_{\Omega}\left(\snr{Dw}^{p}+a(x)\snr{Dw}^{q}\right)\dx,\qquad \quad 0\le a(\cdot)\in C^{0,\alpha}(\Omega),\qquad \quad 1<p\le q,
$$
which has been introduced by Zhikov \cite{zhi86,zhi95,zhi97} in the setting of homogenization of strongly anisotropic materials, and precisely as a model case for the occurrence of \eqref{22}. The coefficient $a(\cdot)$ dictates a switch between the $p$-phase, on the zero set $\{a(\cdot)=0\}$, and the $q$-phase, where $a(\cdot)$ is positive, and the transition between the two can be as abrupt as the H\"older continuity of $a(\cdot)$ allows. Whether \eqref{22} occurs or not is then decided by the competition between the H\"older exponent $\alpha$ and the distance $q-p$ between the two phases. The sharp threshold has been identified only very recently, after a long series of contributions that we recall in Section \ref{sec.local}.\\
\noindent In this paper we consider the nonlocal counterpart of \eqref{21}. With $\Omega\subset \mathbb{R}^{n}$ being an open subset, $n\ge 2$, and $\mathcal{C}_{\Omega}:=(\mathbb{R}^{n}\times \mathbb{R}^{n})\setminus ((\mathbb{R}^{n}\setminus\Omega)\times (\mathbb{R}^{n}\setminus\Omega))$, the nonlocal double phase energy is defined as
\eqn{0}
$$
\begin{array}{c}
\displaystyle
w\mapsto \mathcal{P}(w;\Omega):=\iint_{\mathcal{C}_{\Omega}}\left(\frac{\snr{w(x)-w(y)}^{p}}{\snr{x-y}^{sp}}+a(x,y)\frac{\snr{w(x)-w(y)}^{q}}{\snr{x-y}^{tq}}\right)\frac{\dx\dy}{\snr{x-y}^{n}}\vspace{2mm}\\
\displaystyle
0\le a(\cdot)\in C^{0,\alpha}(\mathbb{R}^{n}\times \mathbb{R}^{n}), \ \ \alpha\in (0,1],\qquad \quad 1<p\le q<\infty, \qquad \quad 0<s\le t<1,
\end{array}
$$
whenever $w\colon \mathbb{R}^{n}\to \mathbb{R}$ is a measurable map. Nonlocal double phase problems have been introduced in \cite{dp19}. The coefficient $a(\cdot,\cdot)$ now switches between two fractional energies of different type and order, that is, the $(s,p)$-energy, on the zero set $\{a(\cdot,\cdot)=0\}$, and the stronger $(t,q)$-energy, where $a(\cdot,\cdot)$ is positive. As in the local case, the interplay between $\alpha$ and the distance between the two phases, here quantified by the number $tq-sp$, is the decisive element when studying fine properties of minima. In \cite{dp19} it has been shown that bounded viscosity solutions to the related integro-differential equations are locally H\"older continuous under the sole boundedness of $a(\cdot,\cdot)$; this is in sharp contrast with the local case, where results of this type require $a(\cdot)$ to be H\"older continuous. Weak solutions have been studied by Byun, Ok \& Song \cite{bos22}, who proved that they are locally bounded when $q\le np/(n-sp)$ and $sp<n$, with no restriction when $sp\ge n$, and that locally bounded weak solutions are locally H\"older continuous provided $a(\cdot,\cdot)$ is H\"older continuous with exponent $\alpha$, and
$$
tq\le sp+\alpha.
$$
This is the nonlocal analog of the condition $q\le p+\alpha$, which guarantees the regularity of bounded minimizers of \eqref{21}, see Section \ref{sec.local}. For the relation between weak and viscosity solutions we refer to \cite{fz23}, while self-improving properties of bounded weak solutions have been obtained in \cite{sm22}.

Even before regularity enters the picture, the interplay between $\alpha$ and $tq-sp$ decides a very basic question: can finite energy maps, and therefore minimizers, be approximated in energy by smooth ones? In other words, does the Lavrentiev phenomenon occur for $\mathcal{P}$? Balci \cite{bal23} recently showed that the answer can be affirmative, as part of a general scheme producing energy gaps for nonlocal and mixed local/nonlocal problems. Her construction takes place in a cube, with a smooth exterior datum, and follows the fractal approach of Balci, Diening \& Surnachev \cite{bds20}, which in turn builds on Zhikov's original idea \cite{zhi86,zhi95}. Roughly speaking, it works as follows. The coefficient $a(\cdot,\cdot)$ is made to degenerate, with order $\alpha$, near a contact set of Cantor type, and this leaves room for a competitor with finite $(s,p)$-energy and no $(t,q)$-energy at all. On the other hand, every smooth map with the same exterior datum is forced to pay a fixed, positive amount of $(t,q)$-energy. Multiplying $a(\cdot,\cdot)$ by a large constant then produces \eqref{22}.

When $sp<n$, the contact set is contained in a hyperplane, and the competitor takes two different constant values on the two halves of a double cone-shaped region surrounding it, being discontinuous only on the contact set itself. Here a genuinely nonlocal feature comes into play: $a(x,y)$ is positive only when $x$ and $y$ lie in the same half of the double cone, so that the $(t,q)$-energy of the competitor vanishes, although its values on the two halves are different. The dimension of the contact set is then tuned in such a way that the jump of the competitor is not seen by the $(s,p)$-energy, while smooth maps, which cannot jump, pay $(t,q)$-energy when passing from one value to the other. This leads to the occurrence of the Lavrentiev phenomenon whenever $tq>sp+\alpha$, see \cite[Section 4]{bal23}. When $sp>n$, maps with finite energy are continuous, and jumps are forbidden. The competitor is then a continuous map obtained by averaging a basic profile with respect to the natural measure of a one-dimensional Cantor set, in the necklace-type geometry of \cite{bds20}, and its H\"older regularity is governed by the dimension $\mathfrak{D}$ of the Cantor set. Finiteness of the $(s,p)$-energy requires $\mathfrak{D}>(sp-n)/(p-1)$, while the gap mechanism works as long as $\mathfrak{D}\le (tq-n-\alpha)/(q-1)$. Choosing $\mathfrak{D}$ in between, it follows that the Lavrentiev phenomenon occurs whenever $(sp-n)/(p-1)<(tq-n-\alpha)/(q-1)$, see \cite[Section 5]{bal23}. The borderline case $sp=n$ can be treated along the same lines, see \cite[Remark 19]{bal23}.

These examples leave open the question of whether the Lavrentiev phenomenon is ruled out in the complementary ranges of parameters. In the subdimensional case $sp<n$ this is expected in view of the regularity results of \cite{bos22}, see \cite[Remark 20]{bal23}. In the superdimensional case $sp>n$ caution is suggested by the local case, where, until very recently, the conditions coming from the known examples and those excluding the phenomenon did not match, see \cite[Remark 28]{bal23} and Section \ref{sec.local}. The aim of this paper is to settle this issue. Our main results, Theorems \ref{t.1} and \ref{t.2} below, assert that the Lavrentiev phenomenon does not occur for $\mathcal{P}$ provided
\eqn{5}
$$
\begin{cases}
    \displaystyle
    \ tq-sp\le \alpha\quad &\mbox{if} \ \ sp\le n\vspace{1.5mm}\\
    \displaystyle
    \ tq-sp-(q-p)\dfrac{sp-n}{p-1}\le \alpha\quad &\mbox{if} \ \ sp>n,
\end{cases}
$$
and, in view of \cite{bal23}, this condition cannot be improved. In the superdimensional regime $sp>n$ the analysis rests on a new approximation result for fractional Sobolev functions, Theorem \ref{t.3} below, which features H\"older continuous maps with an exponent that is larger than the one prescribed by Morrey's embedding theorem. It might be of independent interest.

To state our results, we fix a boundary datum, that is, a measurable map $u_{0}\colon \mathbb{R}^{n}\to \mathbb{R}$ such that
\eqn{34}
$$
u_{0}\in C^{\infty}(\bar{B}_{2})\qquad \mbox{and}\qquad \mathcal{P}(u_{0};B_{2})<\infty,
$$
and introduce the nonlocal Dirichlet classes
\eqn{35}
$$
\begin{cases}
    \displaystyle
    \ \mathcal{D}^{s,p}(u_{0};B_{1},B_{2}):=\left\{w\colon \mathbb{R}^{n}\to \mathbb{R} \, \colon \, w\in W^{s,p}(B_{2}), \ w=u_{0}\mbox{ a.e. in }\mathbb{R}^{n}\setminus B_{1}\right\}\vspace{1.5mm}\\
    \displaystyle
    \ \mathcal{D}^{\infty}(u_{0};B_{1},B_{2}):=\left\{w\in \mathcal{D}^{s,p}(u_{0};B_{1},B_{2}) \, \colon \, w\in C^{\infty}(B_{2})\right\}.
\end{cases}
$$
We refer to Section \ref{sec.pre} for the notation. Condition $\eqref{34}_{2}$ encodes both the behaviour of $u_{0}$ across $\partial B_{2}$ and a weighted integrability condition at infinity; it is for instance satisfied when $u_{0}\in W^{1,\infty}(\mathbb{R}^{n})$. Notice that the energies $\mathcal{P}(w;B_{2})$ and $\mathcal{P}(w;B_{1})$ differ by a finite constant which is independent of $w\in \mathcal{D}^{s,p}(u_{0};B_{1},B_{2})$\footnote{Indeed, it is $\mathcal{C}_{B_{2}}\setminus \mathcal{C}_{B_{1}}=((\mathbb{R}^{n}\setminus B_{1})\times (\mathbb{R}^{n}\setminus B_{1}))\setminus ((\mathbb{R}^{n}\setminus B_{2})\times (\mathbb{R}^{n}\setminus B_{2}))$, and all the maps in $\mathcal{D}^{s,p}(u_{0};B_{1},B_{2})$ agree with $u_{0}$ outside $B_{1}$. The constant in question is therefore bounded by $\mathcal{P}(u_{0};B_{2})$.}. Therefore $\mathcal{P}(\cdot;B_{2})$ and the more customary $\mathcal{P}(\cdot;B_{1})$ share the same minimizers in such classes, cf. \cite{dkp16}.
\begin{theorem}\label{t.1}
Assume $\eqref{0}_{2}$, \eqref{5} and \eqref{34}. For every $w\in \mathcal{D}^{s,p}(u_{0};B_{1},B_{2})$ such that $\mathcal{P}(w;B_{2})<\infty$ there exists a sequence $\{w_{k}\}_{k\in \mathbb{N}}\subset \mathcal{D}^{\infty}(u_{0};B_{1},B_{2})$ such that $w_{k}-u_{0}\in C^{\infty}_{0}(B_{1})$ for every $k\in \mathbb{N}$, and
\eqn{36}
$$
w_{k}\to w \ \ \mbox{strongly in} \ \ W^{s,p}(B_{2})\qquad \mbox{and}\qquad \mathcal{P}(w_{k}-w;B_{2})\to 0.
$$
In particular, $\mathcal{P}(w_{k};B_{2})\to \mathcal{P}(w;B_{2})$ and the Lavrentiev phenomenon does not occur, i.e.,
\eqn{37}
$$
\inf_{w\in \mathcal{D}^{s,p}(u_{0};B_{1},B_{2})}\mathcal{P}(w;B_{2})=\inf_{w\in \mathcal{D}^{\infty}(u_{0};B_{1},B_{2})}\mathcal{P}(w;B_{2}).
$$
\end{theorem}
\noindent The infimum on the left-hand side of \eqref{37} is attained by a unique minimizer $u$, see Corollary \ref{c.1} below, and Theorem \ref{t.1} provides a minimizing sequence of smooth maps converging to $u$ in energy. We have stated Theorem \ref{t.1} on balls for simplicity, but it continues to hold when $B_{1}$ is replaced by any bounded open subset which is star-shaped with respect to a ball, and in particular on cubes, see Remark \ref{r.3}. No a priori boundedness assumption on $w$ is required when $sp\le n$, in accordance with what happens in the local case \cite{bgs22}; when $sp>n$, the map $w-u_{0}$ is automatically bounded, being continuous and compactly supported. Finally, the borderline cases, when equality holds in \eqref{5}, are covered.

A few comments on \eqref{5} are in order. First, $\eqref{5}_{2}$ is equivalent to
\eqn{33}
$$
\frac{tq-n-\alpha}{q-1}\le \frac{sp-n}{p-1},
$$
and the two conditions in \eqref{5} coincide when $sp=n$. Second, formally letting $s=t=1$ in \eqref{5} yields $q\le p+\alpha\max\{1,(p-1)/(n-1)\}$, that is, the sharp bound of the local theory, see Section \ref{sec.local}. Third, \eqref{33} has a transparent meaning in terms of scaling. The number on its right-hand side, that is
\eqn{20.1}
$$
\gamma_{*}:=\frac{sp-n}{p-1},
$$
is the homogeneity exponent of the fundamental solution of the fractional $p$-Laplacean operator, which is the operator associated with the $(s,p)$-part of $\mathcal{P}$; for $s=1$ it reduces to the exponent of $x\mapsto \snr{x}^{(p-n)/(p-1)}$, the fundamental solution of the $p$-Laplacean operator. On the other hand, if $a(\cdot,\cdot)$ is positively homogeneous of degree $\alpha$, then the operator associated with the $(t,q)$-part of $\mathcal{P}$ maps $x\mapsto \snr{x}^{\beta}$ into a function which is homogeneous of degree $\beta(q-1)-tq+\alpha$, and the same scaling argument singles out the exponent $(tq-n-\alpha)/(q-1)$. In other words, \eqref{33} compares the homogeneity exponents of the fundamental solutions of the two phases, the one of the $(t,q)$-phase being computed in the presence of a coefficient that degenerates with order $\alpha$ at the pole. This is exactly the comparison that emerges in the superdimensional examples of \cite{bal23} described above. Fourth, and more importantly, \eqref{5} is sharp. Indeed, when $n\ge 2$ the examples in \cite[Sections 4-5]{bal23} show that the Lavrentiev phenomenon occurs, for suitable choices of the coefficient $a(\cdot,\cdot)$ and of a smooth exterior datum, as soon as $tq>sp+\alpha$ when $sp<n$, and as soon as \eqref{33} fails when $sp>n$. Such examples are built on cubes, which are covered by Remark \ref{r.3}; see also Remark \ref{r.4} for a formulation of our results which is closer to the setting of \cite{bal23}. In particular, Theorem \ref{t.1} shows that the conditions found in \cite{bal23} in the superdimensional case are optimal.

Our second result is the interior counterpart of Theorem \ref{t.1}. No boundary datum is involved here, and finite energy maps are approximated on compactly contained subsets.
\begin{theorem}\label{t.2}
Assume $\eqref{0}_{2}$ and \eqref{5}, and let $w\colon \mathbb{R}^{n}\to \mathbb{R}$ be a measurable map such that $w\in W^{s,p}(\Omega)$ and $\mathcal{P}(w;\Omega)<\infty$. For every open subset $\Omega'\Subset \Omega$ there exists a sequence $\{w_{k}\}_{k\in \mathbb{N}}\subset C^{\infty}(\mathbb{R}^{n})\cap L^{\infty}(\mathbb{R}^{n})$ such that
\eqn{38}
$$
w_{k}\to w \ \ \mbox{strongly in} \ \ W^{s,p}(\Omega')\qquad \mbox{and}\qquad \mathcal{P}(w_{k}-w;\Omega')\to 0.
$$
In particular, $\mathcal{P}(w_{k};\Omega')\to \mathcal{P}(w;\Omega')$.
\end{theorem}
\noindent As a byproduct of the tools developed to establish Theorems \ref{t.1}-\ref{t.2}, we obtain H\"older continuity of minima\footnote{A measurable map $u\colon \mathbb{R}^{n}\to \mathbb{R}$ such that $u\in W^{s,p}(B_{1})$ and $\mathcal{P}(u;B_{1})<\infty$ is a minimizer of \eqref{0} in $B_{1}$ if
$$
\mathcal{P}(u;B_{1})\le \mathcal{P}(u+\varphi;B_{1})
$$
holds whenever $\varphi\colon \mathbb{R}^{n}\to \mathbb{R}$ is a measurable map such that $\varphi\in W^{s,p}(B_{1})$ and $\varphi=0$ a.e. in $\mathbb{R}^{n}\setminus B_{1}$.} of \eqref{0} in the superdimensional case $sp>n$. The exponent is $\gamma_{*}=(sp-n)/(p-1)$, that is, the one of the fundamental solution of the fractional $p$-Laplacean operator, see Section \ref{sec.tec} below for more details.
\begin{theorem}\label{t.4}
Assume that
$$
0\le a\in L^{\infty}(\mathbb{R}^{n}\times\mathbb{R}^{n}),\qquad 1<p,q<\infty,\qquad 0<s,t<1,\qquad sp>n,
$$
and let $u$ be a minimizer of $\eqref{0}_{1}$ in $B_{1}$. Then $u\in C^{0,\gamma_{*}}_{\loc}(B_{1})$, with $\gamma_{*}=(sp-n)/(p-1)$, and
$$
[u]_{0,\gamma_{*};B_{1/2}}\le c\left[\mathcal{P}(u;B_{1})^{1/p}+\mathcal{P}(u;B_{1})^{\frac{q-1}{q(p-1)}}\right]
$$
holds with $c\equiv c(n,s,t,p,q,\nr{a}_{L^{\infty}(\mathbb{R}^{n}\times\mathbb{R}^{n})})$.
\end{theorem}
\noindent The point of Theorem \ref{t.4} is the explicit exponent, independent of $q$. The finiteness of the energy alone gives, via Morrey's embedding theorem, H\"older continuity with exponent $s-n/p$. As for the regularity theory available for nonlocal double phase problems, locally bounded solutions are known to be H\"older continuous with some exponent depending on the data, provided $tq\le sp+\alpha$ \cite{bos22}. Theorem \ref{t.4} instead gives the explicit exponent $\gamma_{*}$, which is larger than $s-n/p$. Notice that estimate only involves the energy of $u$, with two different powers reflecting the two phases of $\mathcal{P}$. Theorem \ref{t.4} is the nonlocal, double phase analog of a very recent result of Baroni \cite{bar26b}. He proved that, when $p>n\ge 2$, solutions to $p$-Laplace type equations with measurable coefficients and measure data are H\"older continuous with the exponent $(p-n)/(p-1)$ of the fundamental solution of the $p$-Laplacean operator, which is optimal in that setting. Let us conclude this part with a few more references on nonlocal double phase problems. Self-improving properties and higher H\"older regularity under VMO-type assumptions on the coefficients have been obtained in \cite{bkk24}, while local boundedness, H\"older continuity and Harnack inequalities for nonlocal problems with more general non-standard growth conditions have been proved in \cite{ckw22,ckw23,bko23}. Finally, a closely related topic is the one of mixed local/nonlocal problems, in which one of the two phases is local, see for instance \cite{dm24,bls25} and, as far as the Lavrentiev phenomenon is again concerned, \cite{bal23}.
\subsection{Local double phase problems}\label{sec.local} Functional \eqref{21} is a prominent example of a nonuniformly elliptic integral with $(p,q)$-growth conditions \cite{mar89,mar91}, and its regularity theory is by now well understood. Minimizers have locally H\"older continuous gradient provided
$$
\frac{q}{p}\le 1+\frac{\alpha}{n}
$$
holds \cite{cm15,bcm18}, and this condition can be relaxed to $q\le p+\alpha$ when considering bounded minimizers \cite{cm15b,bcm18}. Both conditions are sharp, as shown by the counterexamples in \cite{elm04,fmm04}. We refer for instance to \cite{bb90,ho22,ho22b,ho23,dm23,dm23b,dm25,ddp26,bar26} for an overview of sharp regularity results in the nonuniformly elliptic setting. As for the Lavrentiev phenomenon, it occurs when $p<n<n+\alpha<q$ \cite{zhi95,elm04}, while it is ruled out when $q/p<1+\alpha/n$ \cite{elm04}. A substantial step forward was made by Bul\'i\v{c}ek, Gwiazda \& Skrzeczkowski \cite{bgs22}, who proved that the phenomenon does not occur whenever
$$
q\le p+\alpha\max\left\{1,\frac{p}{n}\right\},
$$
without any a priori boundedness assumption on competitors. On the other hand, the fractal constructions of Balci, Diening \& Surnachev \cite{bds20,bds25} show that, when $n\ge 2$, it does occur as soon as
$$
q> p+\alpha\max\left\{1,\frac{p-1}{n-1}\right\}.
$$
The two thresholds coincide when $p\le n$, but they leave a gap in the superdimensional case $p>n$, as $(p-1)/(n-1)>p/n$ in this case. Such a gap has been closed only very recently by H\"ast\"o \& Ok \cite{ho26}, who proved that no Lavrentiev phenomenon occurs in the whole range $q\le p+\alpha\max\{1,(p-1)/(n-1)\}$. The key new insight in \cite{ho26} is that, when $p>n$, functions in $W^{1,p}$ can be uniformly approximated by H\"older continuous ones with exponent $(p-n)/(p-1)$, which is larger than Morrey's exponent $1-n/p$. Theorem \ref{t.3} below is the fractional counterpart of this fact. Notice also that, when $p>n$, the sharp condition $q\le p+\alpha(p-1)/(n-1)$ can be rewritten as
$$
\frac{q-n-\alpha}{q-1}\le \frac{p-n}{p-1},
$$
which is \eqref{33} with $s=t=1$; the scaling interpretation of \eqref{33} given above therefore applies verbatim to the local case. For further results on the Lavrentiev phenomenon for double phase and related functionals, concerning both its occurrence and its absence, we refer to \cite{bs21,dl24,krs25} and related references.
\subsection{Techniques}\label{sec.tec} The classical route to exclude the Lavrentiev phenomenon for double phase functionals goes through mollification \cite{elm04,bgs22}. With $w$ being a finite energy map and $w_{\varepsilon}$ being its mollification at scale $\varepsilon$, Jensen's inequality allows to control the $(t,q)$-part of the energy of $w_{\varepsilon}$ via the one of $w$, provided the coefficient $a(\cdot,\cdot)$ is replaced by its infimum at scale $\varepsilon$. By $\eqref{0}_{2}$, this generates an error of the type
\eqn{39}
$$
\varepsilon^{\alpha}\iint \frac{\snr{w_{\varepsilon}(x)-w_{\varepsilon}(y)}^{q}}{\snr{x-y}^{n+tq}}\dx\dy,
$$
which cannot be bounded via the energy of $w$, as $w$ might not belong to $W^{t,q}$ at all. The integral in \eqref{39} must therefore be controlled using only the $(s,p)$-part of the energy, plus whatever additional regularity of $w$ is available for free. Specifically, in Section \ref{sec.smooth} we show that, if $w\in C^{0,\gamma}$ for some $\gamma\in (0,s]$, then such an integral blows up at most like $\varepsilon^{-\vartheta}$, with $\vartheta:=tq-sp-(q-p)\gamma$, and that this suffices to approximate $w$ in energy as soon as $\vartheta\le \alpha$, see Remark \ref{r.2}. Bounded maps formally correspond to the choice $\gamma=0$, in which case $\vartheta\le \alpha$ is exactly $\eqref{5}_{1}$; boundedness can in turn be achieved at no cost by means of a standard truncation, as observed in \cite{bgs22} in the local case. When $sp>n$, Morrey's embedding theorem gives $\gamma=s-n/p$, and this leads to the nonlocal analog of the bound in \cite{bgs22}, which is not the sharp one. The point is now that, as far as approximation is concerned, $w$ can be replaced by maps enjoying a better H\"older continuity exponent. This is the content of the following:
\begin{theorem}\label{t.3}
Let $s\in (0,1)$ and $p>1$ be such that $sp>n$, and let $w\in W^{s,p}(\mathbb{R}^{n})$. For every $k>0$ there exists $w_{k}\in W^{s,p}(\mathbb{R}^{n})\cap C^{0,\gamma_{*}}(\mathbb{R}^{n})$, with $\gamma_{*}$ as in \eqref{20.1}, such that $\snr{w_{k}}\le \snr{w}$ and $\snr{w_{k}(x)-w_{k}(y)}\le \snr{w(x)-w(y)}$ hold for all $x,y\in \mathbb{R}^{n}$, and
\eqn{20.2}
$$
\nr{w_{k}-w}_{L^{\infty}(\mathbb{R}^{n})}\le \frac{[w]_{s,p;\mathbb{R}^{n}}^{p}}{k},\qquad \quad [w_{k}]_{0,\gamma_{*};\mathbb{R}^{n}}\le ck^{1/(p-1)},
$$
with $c\equiv c(n,s,p)$. Moreover, $w_{k}\to w$ strongly in $W^{s,p}(\mathbb{R}^{n})$ as $k\to \infty$.
\end{theorem}
\noindent Theorem \ref{t.3} is the fractional counterpart of \cite[Lemma 1.1]{ho26}. Note that $s-n/p<\gamma_{*}<s$, and that using $\gamma=\gamma_{*}$ in the scheme described above leads precisely to $\eqref{5}_{2}$. By the sharpness of \eqref{5}, the exponent $\gamma_{*}$ cannot be improved, see Remark \ref{r.5}. The estimates in \eqref{20.2} are consistent with Morrey's embedding theorem, in the sense that the latter can be recovered by optimizing with respect to $k$\footnote{For $x,y\in \mathbb{R}^{n}$, estimates \eqref{20.2} give $\snr{w(x)-w(y)}\le 2\nr{w_{k}-w}_{L^{\infty}(\mathbb{R}^{n})}+\snr{w_{k}(x)-w_{k}(y)}\le 2[w]_{s,p;\mathbb{R}^{n}}^{p}/k+ck^{1/(p-1)}\snr{x-y}^{\gamma_{*}}$ and the choice $k=[w]_{s,p;\mathbb{R}^{n}}^{p-1}\snr{x-y}^{-\gamma_{*}(p-1)/p}$ yields $\snr{w(x)-w(y)}\le c[w]_{s,p;\mathbb{R}^{n}}\snr{x-y}^{s-n/p}$.}. The maps $w_{k}$ are obtained by a truncation procedure that takes place in the target space, rather than in the domain, as it usually happens when dealing with Lipschitz or H\"older truncations. The starting point is the function
$$
\mathbb{R}\ni \lambda\mapsto W(\lambda):=2\int_{\{w<\lambda\}}
\int_{\{w>\lambda\}}
\frac{\snr{w(x)-w(y)}^{p-1}}{\snr{x-y}^{n+sp}}\dy\dx,
$$
which quantifies the amount of fractional energy of $w$ concentrating on the level $\lambda$, as it measures the interactions between the sublevel and the superlevel set of $w$ at height $\lambda$. It obeys the identity
\eqn{40}
$$
\int_{\mathbb{R}}W(\lambda)\d\lambda=[w]_{s,p;\mathbb{R}^{n}}^{p}.
$$
In the local case, the role of $W(\lambda)$ is played by the integral of $\snr{Dw}^{p-1}$ over the level set $\{w=\lambda\}$, with respect to the $(n-1)$-dimensional Hausdorff measure, and \eqref{40} is nothing but the coarea formula. The map $w_{k}$ is then defined by removing from the target all those levels $\lambda$ such that $W(\lambda)>k$, that is,
$$
w_{k}:=T_{k}(w),\qquad \quad T_{k}(z):=\int_{0}^{z}\mathds{1}_{\{W\le k\}}(\lambda)\d\lambda.
$$
By \eqref{40}, the set of removed levels has measure not exceeding $[w]_{s,p;\mathbb{R}^{n}}^{p}/k$, and this gives the first inequality in \eqref{20.2}. On the other hand, by construction, on every ball $B_{\rr}$ the fractional energy of $w_{k}$ is linearly controlled by its oscillation, that is, $[w_{k}]_{s,p;B_{\rr}}^{p}\le k\osc_{B_{\rr}}w_{k}$. Matching this information with Morrey's embedding theorem on $B_{\rr}$ yields
$$
\Big(\osc_{B_{\rr}}w_{k}\Big)^{p}\le c\rr^{sp-n}[w_{k}]_{s,p;B_{\rr}}^{p}\le ck\rr^{sp-n}\osc_{B_{\rr}}w_{k},
$$
and the second inequality in \eqref{20.2} follows.

The appearance of $\gamma_{*}$, and of the factor $k^{1/(p-1)}$, in \eqref{20.2} is not accidental, and the reason is best seen at a formal level, see \cite{bar26b} for the analogous local argument. Let $\Gamma$ be the fundamental solution of the fractional $p$-Laplacean operator, so that, when $sp>n$, it is $\Gamma(x)=-c_{\Gamma}\snr{x}^{\gamma_{*}}$ for a normalization constant $c_{\Gamma}>0$, and let $W_{\Gamma}$ be defined as $W$ above, with $\Gamma$ replacing $w$. Formally testing the equation solved by $\Gamma$ with the characteristic function of the superlevel set $\{\Gamma>\lambda\}$, which contains the origin for every $\lambda<0$, we find that $W_{\Gamma}$ is constant on $(-\infty,0)$, that is, on the whole range of $\Gamma$. In other words, the fundamental solution spreads its energy evenly among its level sets, exactly as it happens in the local case, where the flux of $\snr{D\Gamma}^{p-2}D\Gamma$ through the level sets of $\Gamma$ is constant. As $W_{\kappa\Gamma}(\kappa\lambda)=\kappa^{p-1}W_{\Gamma}(\lambda)$ for $\kappa>0$, the truncation at level $k$ leaves $\kappa\Gamma$ untouched when $\kappa\le ck^{1/(p-1)}$, for a suitable constant $c$, and flattens it to zero otherwise. Since $[\kappa\Gamma]_{0,\gamma_{*};\mathbb{R}^{n}}=\kappa[\Gamma]_{0,\gamma_{*};\mathbb{R}^{n}}$, this is exactly the threshold described by the second inequality in \eqref{20.2}. Truncation procedures of this type can be performed with respect to general functions of the level $\lambda$, and for this reason in Section \ref{sec.tru} we develop a small set of tools concerning \emph{relative truncations}, of which standard truncations are a special instance. The construction leading to Theorem \ref{t.3} is in turn related to the H\"older truncation methods based on the use of sharp fractional maximal operators in the domain \cite{dmn26}, and the two approaches can be quantitatively compared, see Remark \ref{r.truncation}. Once Theorem \ref{t.3} is available, the proofs of Theorems \ref{t.1} and \ref{t.2} proceed by smoothing. For Theorem \ref{t.1} we use the mollification with squeezing of \cite{bgs22}, which preserves the boundary datum. With respect to the local case, two additional difficulties arise. The first is that the energy involves long-range interactions, which are not affected by the H\"older continuity of $a(\cdot,\cdot)$ at small scales and must be treated separately. The second is that the integral in \eqref{39} has to be split into a near-diagonal part, where the smoothness of $w_{\varepsilon}$ is used, and an off-diagonal one, where the gain comes from the regularity of $w$ via a pointwise argument. A careful analysis of the two pieces reveals that, as $\varepsilon\to 0$, the first one vanishes, while the second one is dominated by a sequence converging in $L^{1}$, also in the borderline case $\vartheta=\alpha$. This allows to prove strong convergence in energy of the mollified maps by means of a suitable version of the dominated convergence theorem, without passing to convex combinations.

\subsubsection*{Plan of the paper} In Section \ref{sec.pre} we fix the notation and collect a few preliminary facts on fractional Sobolev spaces. Section \ref{sec.tru} is devoted to relative truncations and contains the proof of Theorem \ref{t.3}, which is actually obtained in a more general, local form in Proposition \ref{p.2}. Section \ref{sec.smooth} contains the quantitative estimates for mollifications of H\"older continuous or bounded maps, together with the related convergence results. Finally, Section \ref{sec.proofs} contains the proofs of
Theorems \ref{t.1}, \ref{t.2} and \ref{t.4}. 
\subsection*{AI Declaration.} This paper is part of a project started at the beginning of September 2026. The authors used LLMs to assist with language editing, presentation and optimization of the proofs. The ideas and techniques belong to the authors, who take full responsibility for the content of the paper.

\section{Preliminaries}\label{sec.pre}
\subsection{Notation} In this paper $n\ge 2$ denotes an integer and, unless otherwise specified, $\Omega\subset \mathbb{R}^{n}$ denotes an open subset. We denote by $c$ a general constant larger than one. Different occurrences from line to line will be still denoted by $c$, while special occurrences will be denoted by $c_{*},\ti{c}$ or the like. Relevant dependencies on parameters will be emphasized by putting them in parentheses, i.e., $c\equiv c(n,p)$ means that $c$ depends on $n$ and $p$. We denote by $B_{r}(x_{0}):=\{x\in \mathbb{R}^{n}\colon \snr{x-x_{0}}<r\}$ the open ball with center $x_{0}$ and radius $r>0$; when the center is the origin we omit denoting it, that is, $B_{r}\equiv B_{r}(0)$. With $A,B\subset \mathbb{R}^{n}$ being two sets, $A+B:=\{x+y\colon x\in A, \ y\in B\}$ denotes their Minkowski sum, so that $A+B_{\delta}$ is the open $\delta$-neighbourhood of $A$, while $A\Subset B$ means that the closure of $A$ is compact and contained in $B$. As usual, $\dist(A,B):=\inf\{\snr{x-y}\colon x\in A, \ y\in B\}$, with the convention that $\dist(A,\emptyset)=\infty$. We denote by $\snr{A}$ the $n$-dimensional Lebesgue measure of a measurable set $A\subset \mathbb{R}^{n}$, and $\omega_{n}:=\snr{B_{1}}$. In order to avoid ambiguities, the Lebesgue measure on the real line, when this is regarded as the target space of scalar maps, will be instead denoted by $\mathcal{L}^{1}$. By $\mathds{1}_{A}$ we denote the indicator function of a set $A$. With $A\subset \mathbb{R}^{n}$ being a measurable subset such that $0<\snr{A}<\infty$, and with $g\in L^{1}(A)$, we denote
$$
(g)_{A}\equiv \dashint_{A}g(x)\dx:=\frac{1}{\snr{A}}\int_{A}g(x)\dx
$$
its integral average. With $g\colon A\to \mathbb{R}$ and $\gamma\in (0,1]$, we set
$$
\osc_{A}g:=\sup_{x,y\in A}\snr{g(x)-g(y)},\qquad \quad [g]_{0,\gamma;A}:=\sup_{x,y\in A, \, x\not=y}\frac{\snr{g(x)-g(y)}}{\snr{x-y}^{\gamma}}.
$$
The space $C^{0,\gamma}(A)$ consists of all bounded maps $g$ such that $[g]_{0,\gamma;A}<\infty$, and it is equipped with the norm $\nr{g}_{C^{0,\gamma}(A)}:=\sup_{x\in A}\snr{g(x)}+[g]_{0,\gamma;A}$. We say that $g\in C^{0,\gamma}_{\loc}(\Omega)$ if $g\in C^{0,\gamma}(\Omega')$ whenever $\Omega'\Subset \Omega$ is an open subset. The same notation applies when $A$ is a subset of $\mathbb{R}^{n}\times \mathbb{R}^{n}$, and this explains the meaning of $\eqref{0}_{2}$. As usual, $C^{\infty}_{0}(\Omega)$ denotes the space of smooth functions with compact support in $\Omega$, which are tacitly extended to zero outside $\Omega$. We say that a measurable map $u_{0}\colon \mathbb{R}^{n}\to \mathbb{R}$ belongs to $C^{\infty}(\bar{B}_{2})$ if its restriction to $B_{2}$ coincides with the one of a function which is smooth in a neighbourhood of $\bar{B}_{2}$. With $w\colon \mathbb{R}^{n}\to \mathbb{R}$ being a map and $x,y\in \mathbb{R}^{n}$, we denote by
\eqn{44}
$$
I_{w}(x,y):=\left(\min\{w(x),w(y)\},\max\{w(x),w(y)\}\right)
$$
the open interval with endpoints $w(x)$ and $w(y)$, so that $\mathcal{L}^{1}(I_{w}(x,y))=\snr{w(x)-w(y)}$. Throughout the paper, $\eta\in C^{\infty}_{0}(B_{1})$ denotes a fixed, nonnegative, radially symmetric mollifier such that $\nr{\eta}_{L^{1}(\mathbb{R}^{n})}=1$ and, for $\varepsilon>0$, we let $\eta_{\varepsilon}(x):=\varepsilon^{-n}\eta(x/\varepsilon)$. As $\eta$ is fixed once and for all, constants depending on $\eta$ will be simply indicated as depending on $n$. Finally, in order to shorten the notation, we shall denote
$$\data:=(n,s,t,p,q,\alpha,\nr{a}_{C^{0,\alpha}(\mathbb{R}^{n}\times \mathbb{R}^{n})}).$$
\subsection{Fractional Sobolev spaces and energies} With $A\subset \mathbb{R}^{n}$ being an open subset, $s\in (0,1)$ and $p\in [1,\infty)$, the fractional Sobolev space $W^{s,p}(A)$ is the set of those maps $w\in L^{p}(A)$ such that the Gagliardo seminorm
$$
[w]_{s,p;A}:=\left(\iint_{A\times A}\frac{\snr{w(x)-w(y)}^{p}}{\snr{x-y}^{n+sp}}\dx\dy\right)^{1/p}
$$
is finite. This is a Banach space when equipped with the norm $\nr{w}_{W^{s,p}(A)}:=\nr{w}_{L^{p}(A)}+[w]_{s,p;A}$. For the basic properties of fractional Sobolev spaces we refer to \cite{dpv12}. With some abuse of notation, when $w\colon \mathbb{R}^{n}\to \mathbb{R}$ is a measurable map, by writing $w\in W^{s,p}(A)$ we mean that the restriction of $w$ to $A$ belongs to $W^{s,p}(A)$. In the superdimensional case $sp>n$, maps in $W^{s,p}(A)$ will be always identified with their continuous representative in $A$, whose existence follows from Lemma \ref{l.3} below. For the ease of notation, let us introduce
\begin{flalign}\label{7}
H(x,y;w_{1},w_{2}):=\frac{\snr{w_{1}-w_{2}}^{p}}{\snr{x-y}^{n+sp}}+a(x,y)\frac{\snr{w_{1}-w_{2}}^{q}}{\snr{x-y}^{n+tq}},
\end{flalign}
which is defined for all $(x,y,w_{1},w_{2})\in \mathbb{R}^{n}\times \mathbb{R}^{n}\times \mathbb{R}\times \mathbb{R}$ such that $x\not =y$, so that the functional in \eqref{0} reads as
$$
\mathcal{P}(w;\Omega)=\iint_{\mathcal{C}_{\Omega}}H(x,y;w(x),w(y))\dx\dy.
$$
It is convenient to decouple the two phases. With $w\colon \mathbb{R}^{n}\to \mathbb{R}$ being a measurable map, for $x\not =y$ we define
\eqn{23}
$$
P(w;x,y):=\frac{w(x)-w(y)}{\snr{x-y}^{s+n/p}},\qquad \quad Q(w;x,y):=a(x,y)^{1/q}\, \frac{w(x)-w(y)}{\snr{x-y}^{t+n/q}},
$$
so that $H(x,y;w(x),w(y))=\snr{P(w;x,y)}^{p}+\snr{Q(w;x,y)}^{q}$ and therefore
\eqn{24}
$$
\mathcal{P}(w;\Omega)=\nr{P(w;\cdot)}_{L^{p}(\mathcal{C}_{\Omega})}^{p}+\nr{Q(w;\cdot)}_{L^{q}(\mathcal{C}_{\Omega})}^{q}.
$$
The advantage of this notation is that both the maps $w\mapsto P(w;\cdot)$ and $w\mapsto Q(w;\cdot)$ are linear. As a consequence, recalling that $p\le q$, Minkowski's inequality and \eqref{24} give
\eqn{25}
$$
\mathcal{P}(w_{1}+w_{2};\Omega)\le 2^{q-1}\left[\mathcal{P}(w_{1};\Omega)+\mathcal{P}(w_{2};\Omega)\right]
$$
for all measurable maps $w_{1},w_{2}\colon \mathbb{R}^{n}\to \mathbb{R}$, and
\eqn{26}
$$
\mathcal{P}(w;\Omega)<\infty \quad \mbox{and} \quad \mathcal{P}(w_{k}-w;\Omega)\to 0\ \Longrightarrow \ \mathcal{P}(w_{k};\Omega)\to \mathcal{P}(w;\Omega).
$$
Moreover, as $\Omega_{1}\subset \Omega_{2}$ implies $\mathcal{C}_{\Omega_{1}}\subset \mathcal{C}_{\Omega_{2}}$, we have
\eqn{27}
$$
\Omega_{1}\subset \Omega_{2} \ \Longrightarrow \ \mathcal{P}(w;\Omega_{1})\le \mathcal{P}(w;\Omega_{2}),
$$
with equality when $w=0$ a.e. in $\mathbb{R}^{n}\setminus \Omega_{1}$. Indeed, in this case the integrand vanishes a.e. on $\mathcal{C}_{\Omega_{2}}\setminus \mathcal{C}_{\Omega_{1}}\subset (\mathbb{R}^{n}\setminus \Omega_{1})\times (\mathbb{R}^{n}\setminus \Omega_{1})$. We proceed with a few basic inequalities.
\begin{lemma}\label{l.3}
Let $B_{\rr}(x_{0})\subset \mathbb{R}^{n}$ be a ball and $v\in W^{s,p}(B_{\rr}(x_{0}))$, with $s\in (0,1)$ and $p\in [1,\infty)$. Then
\eqn{28}
$$
\int_{B_{\rr}(x_{0})}\snr{v-(v)_{B_{\rr}(x_{0})}}^{p}\dx\le c\rr^{sp}[v]_{s,p;B_{\rr}(x_{0})}^{p}
$$
holds with $c\equiv c(n,p)$. If, in addition, $sp>n$, then $v$ admits a continuous representative in $B_{\rr}(x_{0})$, still denoted by $v$, such that
\eqn{29}
$$
\osc_{B_{\rr}(x_{0})}v\le c\rr^{s-n/p}[v]_{s,p;B_{\rr}(x_{0})}
$$
holds with $c\equiv c(n,s,p)$.
\end{lemma}
\begin{proof}
By Jensen's inequality, for a.e. $x\in B_{\rr}(x_{0})$ we have
$$
\snr{v(x)-(v)_{B_{\rr}(x_{0})}}^{p}\le \dashint_{B_{\rr}(x_{0})}\snr{v(x)-v(y)}^{p}\dy\le \frac{(2\rr)^{n+sp}}{\omega_{n}\rr^{n}}\int_{B_{\rr}(x_{0})}\frac{\snr{v(x)-v(y)}^{p}}{\snr{x-y}^{n+sp}}\dy,
$$
and \eqref{28} follows integrating with respect to $x$. As for \eqref{29}, letting $\ti{v}(x):=v(x_{0}+\rr x)$ for $x\in B_{1}$, a change of variables gives $[\ti{v}]_{s,p;B_{1}}=\rr^{s-n/p}[v]_{s,p;B_{\rr}(x_{0})}$, so that we can reduce to the case $B_{\rr}(x_{0})\equiv B_{1}$. In this situation the fractional Morrey embedding theorem \cite[Theorem 8.2]{dpv12}, applied to $v-(v)_{B_{1}}$, and \eqref{28}, yield that $v$ has a continuous representative such that
$$
[v]_{0,s-n/p;B_{1}}\le c\nr{v-(v)_{B_{1}}}_{L^{p}(B_{1})}+c[v]_{s,p;B_{1}}\le c[v]_{s,p;B_{1}},
$$
where $c\equiv c(n,s,p)$. Then \eqref{29} follows as $\osc_{B_{1}}v\le 2[v]_{0,s-n/p;B_{1}}$.
\end{proof}
\noindent The next lemma deals with zero extensions; compare with \cite[Remark 4.2]{dmn26}.
\begin{lemma}\label{l.4}
Let $v\colon \mathbb{R}^{n}\to \mathbb{R}$ be a measurable map such that $v\in W^{s,p}(B_{2})$ and $v=0$ a.e. in $\mathbb{R}^{n}\setminus B_{1}$, with $s\in (0,1)$ and $p\in [1,\infty)$. Then $v\in W^{s,p}(\mathbb{R}^{n})$ and
\eqn{30}
$$
\nr{v}_{L^{p}(\mathbb{R}^{n})}^{p}+[v]_{s,p;\mathbb{R}^{n}}^{p}\le c[v]_{s,p;B_{2}}^{p}
$$
holds with $c\equiv c(n,s,p)$. If, in addition, $sp>n$, then $v$ admits a representative which is continuous on $\mathbb{R}^{n}$ and vanishes everywhere in $\mathbb{R}^{n}\setminus B_{1}$.
\end{lemma}
\begin{proof}
Recalling that $v=0$ a.e. in $B_{2}\setminus B_{1}$, for a.e. $x\in B_{1}$ we have
$$
\snr{v(x)}^{p}=\dashint_{B_{2}\setminus B_{1}}\snr{v(x)-v(y)}^{p}\dy\le \frac{3^{n+sp}}{(2^{n}-1)\omega_{n}}\int_{B_{2}}\frac{\snr{v(x)-v(y)}^{p}}{\snr{x-y}^{n+sp}}\dy,
$$
so that, integrating over $B_{1}$, we find $\nr{v}_{L^{p}(\mathbb{R}^{n})}^{p}=\nr{v}_{L^{p}(B_{1})}^{p}\le c[v]_{s,p;B_{2}}^{p}$, with $c\equiv c(n,p)$. Next, as $\snr{x-y}\ge 1$ whenever $x\in B_{1}$ and $y\in \mathbb{R}^{n}\setminus B_{2}$, we have
\begin{eqnarray*}
[v]_{s,p;\mathbb{R}^{n}}^{p}&=&[v]_{s,p;B_{2}}^{p}+2\int_{B_{1}}\snr{v(x)}^{p}\left(\int_{\mathbb{R}^{n}\setminus B_{2}}\frac{\dy}{\snr{x-y}^{n+sp}}\right)\dx\nonumber \\
&\le&[v]_{s,p;B_{2}}^{p}+2\nr{v}_{L^{p}(B_{1})}^{p}\int_{\mathbb{R}^{n}\setminus B_{1}}\frac{\dz}{\snr{z}^{n+sp}}=[v]_{s,p;B_{2}}^{p}+\frac{2n\omega_{n}}{sp}\nr{v}_{L^{p}(B_{1})}^{p},
\end{eqnarray*}
and \eqref{30} follows merging the content of the last two displays. Finally, when $sp>n$, the continuous representative of $v$ in $B_{2}$ provided by Lemma \ref{l.3} vanishes in $B_{2}\setminus B_{1}$, so that extending it to zero outside $B_{2}$ gives a continuous function on $\mathbb{R}^{n}$.
\end{proof}
\noindent We shall repeatedly use the following variant of Lebesgue's dominated convergence theorem. We report its elementary proof for completeness.
\begin{lemma}\label{l.5}
Let $E\subset \mathbb{R}^{N}$, $N\ge 1$, be a measurable subset and $m\in [1,\infty)$. Let $\{f_{j}\}_{j\in \mathbb{N}}$ and $f$ be measurable functions on $E$ and $\{g_{j}\}_{j\in \mathbb{N}}\subset L^{1}(E)$ be such that
$$
f_{j}\to f \ \ \mbox{a.e. in} \ \ E,\qquad \quad \snr{f_{j}}^{m}\le g_{j} \ \ \mbox{a.e. in} \ \ E,\qquad \quad g_{j}\to g \ \ \mbox{strongly in} \ \ L^{1}(E).
$$
Then $f\in L^{m}(E)$ and $f_{j}\to f$ strongly in $L^{m}(E)$.
\end{lemma}
\begin{proof}
It is sufficient to prove that every subsequence of $\{f_{j}\}$ admits a further subsequence converging to $f$ in $L^{m}(E)$. Any subsequence admits a further one, not relabelled, such that $g_{j}\to g$ a.e. in $E$. Then $\snr{f}^{m}\le g$ holds a.e. in $E$, so that $f\in L^{m}(E)$, and the functions
$
h_{j}:=2^{m-1}(g_{j}+g)-\snr{f_{j}-f}^{m}
$
are nonnegative a.e. in $E$, and converge to $2^{m}g$ a.e. in $E$. Fatou's lemma then gives
$$
2^{m}\int_{E}g\dx\le \liminf_{j\to \infty}\int_{E}h_{j}\dx=2^{m}\int_{E}g\dx-\limsup_{j\to \infty}\int_{E}\snr{f_{j}-f}^{m}\dx,
$$
that is, $\nr{f_{j}-f}_{L^{m}(E)}\to 0$.
\end{proof}
\noindent Finally, we recall the continuity in $L^{m}$ of translations and dilations.
\begin{lemma}\label{l.0}
Let $N\ge 1$, $m\in [1,\infty)$ and $F\in L^{m}(\mathbb{R}^{N})$. Then
\eqn{31}
$$
\lim_{(\delta,\xi)\to (0,0)}\int_{\mathbb{R}^{N}}\left|\, F\left(\frac{X}{1-\delta}-\xi\right)-F(X)\, \right|^{m}\, {\rm d}X=0,
$$
where the limit is taken with respect to $\delta\in [0,1/2]$ and $\xi\in \mathbb{R}^{N}$.
\end{lemma}
\begin{proof}
Changing variables we see that the $L^{m}$-norm of $X\mapsto F(X/(1-\delta)-\xi)$ equals \[
(1-\delta)^{N/m}\nr{F}_{L^{m}(\mathbb{R}^{N})}\le \nr{F}_{L^{m}(\mathbb{R}^{N})}.
\] 
Therefore, with $\kappa>0$ being arbitrary and $\Phi$ being a continuous function with compact support such that $\nr{F-\Phi}_{L^{m}(\mathbb{R}^{N})}\le \kappa$, the triangle inequality allows to bound the $m$-th root of the integral in \eqref{31} by $2\kappa$, plus the corresponding quantity with $\Phi$ replacing $F$. This last one vanishes as $(\delta,\xi)\to (0,0)$. Indeed, if $\Phi$ is supported in the ball of $\mathbb{R}^{N}$ centered at the origin with radius $R\geq 1$, and $\snr{\xi}\le 1$, then $X\mapsto \Phi(X/(1-\delta)-\xi)-\Phi(X)$ is supported in the concentric ball with radius $2R$, where $\snr{X/(1-\delta)-\xi-X}\le 4\delta R+\snr{\xi}$, and the uniform continuity of $\Phi$ applies. The assertion follows as $\kappa$ is arbitrary.
\end{proof}
\section{Truncations in the target space}\label{sec.tru}
\subsection{Relative truncations} Truncation operators are usually built by cutting the values of a map at a prescribed height. Here we consider a more flexible procedure, in which a measurable set of levels, selected by means of a given function $f$, is removed from the target.
\begin{definition}[Relative truncation]\label{d.1}
Let $f\colon \mathbb{R}\to [0,\infty]$ be a measurable function and $k>0$. The truncation operator relative to $f$, at level $k$, is defined as
\eqn{45}
$$
T_{k}^{f}(z):=\int_{0}^{z}\mathds{1}_{F_{k}}(\lambda)\d\lambda,\qquad \quad F_{k}:=\{\lambda\in \mathbb{R}\colon f(\lambda)\le k\},
$$
for every $z\in \mathbb{R}$, with the usual convention that the integral over $(0,z)$ equals minus the integral over $(z,0)$ when $z<0$. Given a map $w\colon \mathbb{R}^{n}\to \mathbb{R}$, we call $T_{k}^{f}(w)$ the truncation of $w$ relative to $f$, at level $k$.
\end{definition}
\noindent The standard truncation operator is recovered by taking $f(\lambda)=\snr{\lambda}$. In this case $F_{k}=[-k,k]$ and
\eqn{46}
$$
T_{k}^{f}(z)=\max\{-k,\min\{z,k\}\}\qquad \mbox{for every} \ \ z\in \mathbb{R}.
$$
In general, relative truncations leave untouched the increments of $w$ across the set of levels $F_{k}$, and kill those across its complement. This is the content of the next lemma.
\begin{lemma}\label{l.7}
Let $f$, $k$ and $T_{k}^{f}$ be as in Definition \ref{d.1}.
\begin{itemize}
\item[(i)] Both $T_{k}^{f}$ and ${\rm Id}-T_{k}^{f}$ are nondecreasing, $1$-Lipschitz and vanish at zero. Moreover, whenever $m_{1},m_{2}\in \mathbb{R}$ are such that $m_{1}\le m_{2}$, it holds that
\eqn{0.3}
$$
\begin{cases}
    \displaystyle
    \ T_{k}^{f}(m_{2})-T_{k}^{f}(m_{1})=\mathcal{L}^{1}\left((m_{1},m_{2})\cap F_{k}\right)\vspace{1.5mm}\\
    \displaystyle
    \ (m_{2}-T_{k}^{f}(m_{2}))-(m_{1}-T_{k}^{f}(m_{1}))=\mathcal{L}^{1}\left((m_{1},m_{2})\setminus F_{k}\right).
\end{cases}
$$
\item[(ii)] If $w\colon \mathbb{R}^{n}\to \mathbb{R}$ is a map and $w_{k}:=T_{k}^{f}(w)$, then, with $I_{w}(\cdot)$ as in \eqref{44},
\eqn{0.4}
$$
\begin{cases}
    \displaystyle
    \ \snr{w_{k}(x)-w_{k}(y)}=\mathcal{L}^{1}(I_{w}(x,y)\cap F_{k})\le \snr{w(x)-w(y)}\vspace{1.5mm}\\
    \displaystyle
    \ \snr{(w-w_{k})(x)-(w-w_{k})(y)}=\mathcal{L}^{1}(I_{w}(x,y)\setminus F_{k})\le \snr{w(x)-w(y)}
\end{cases}
$$
and
\eqn{47}
$$
\snr{w_{k}(x)}\le \snr{w(x)},\qquad \quad \snr{w(x)-w_{k}(x)}\le \min\left\{\snr{w(x)},\mathcal{L}^{1}(\mathbb{R}\setminus F_{k})\right\}
$$
hold for all $x,y\in \mathbb{R}^{n}$.
\item[(iii)] If $w\colon \mathbb{R}^{n}\to \mathbb{R}$ is bounded on a set $A\subset \mathbb{R}^{n}$, then, with $w_{k}$ as in \emph{(ii)}, it holds that
\eqn{48}
$$
\osc_{A}w_{k}=\mathcal{L}^{1}\left(\Big(\inf_{A}w,\sup_{A}w\Big)\cap F_{k}\right).
$$
\end{itemize}
\end{lemma}
\begin{proof}
By the very definition in \eqref{45}, for every $z\in \mathbb{R}$ we have
$$
z-T_{k}^{f}(z)=\int_{0}^{z}\left(1-\mathds{1}_{F_{k}}(\lambda)\right)\d\lambda=\int_{0}^{z}\mathds{1}_{\mathbb{R}\setminus F_{k}}(\lambda)\d\lambda.
$$
Both $T_{k}^{f}$ and ${\rm Id}-T_{k}^{f}$ are therefore integral functions of measurable densities with values in $[0,1]$. Thus they are nondecreasing, $1$-Lipschitz and vanish at zero, and \eqref{0.3} follows by the additivity of the integral. This proves \emph{(i)}. As for \emph{(ii)}, fix $x,y\in \mathbb{R}^{n}$ and apply \eqref{0.3} with $m_{1}:=\min\{w(x),w(y)\}$ and $m_{2}:=\max\{w(x),w(y)\}$, so that $(m_{1},m_{2})=I_{w}(x,y)$. Since $T_{k}^{f}$ and ${\rm Id}-T_{k}^{f}$ are nondecreasing, the left-hand sides in \eqref{0.3} equal $\snr{w_{k}(x)-w_{k}(y)}$ and $\snr{(w-w_{k})(x)-(w-w_{k})(y)}$, respectively, and \eqref{0.4} follows recalling that $\mathcal{L}^{1}(I_{w}(x,y))=\snr{w(x)-w(y)}$. Inequalities \eqref{47} follow in a similar way, this time applying \eqref{0.3} to the interval with endpoints $0$ and $w(x)$, and using that $T_{k}^{f}(0)=0$. Finally, as for \emph{(iii)}, observe that $T_{k}^{f}$ is nondecreasing and continuous, therefore it is $\sup_{A}w_{k}=T_{k}^{f}(\sup_{A}w)$ and $\inf_{A}w_{k}=T_{k}^{f}(\inf_{A}w)$. Then \eqref{48} follows from $\eqref{0.3}_{1}$.
\end{proof}
\noindent Relative truncations approximate the original map in energy as soon as the removed set of levels shrinks to a negligible one.
\begin{lemma}\label{l.8}
Let $f\colon \mathbb{R}\to [0,\infty]$ be a measurable function which is finite a.e., and let $w\colon \mathbb{R}^{n}\to \mathbb{R}$ be a measurable map such that $w\in W^{s,p}(\Omega)$. With $w_{k}:=T_{k}^{f}(w)$, $k>0$, being the truncations of $w$ relative to $f$, we have $w_{k}\in W^{s,p}(\Omega)$, $\mathcal{P}(w_{k};\Omega)\le \mathcal{P}(w;\Omega)$, $w_{k}\to w$ everywhere in $\mathbb{R}^{n}$ as $k\to \infty$, and
\eqn{20}
$$
\lim_{k\to\infty} \, \nr{w_{k}-w}_{W^{s,p}(\Omega)}=0.
$$
If, in addition, $\mathcal{P}(w;\Omega)<\infty$, then
\eqn{49}
$$
\lim_{k\to\infty} \, \mathcal{P}(w_{k}-w;\Omega)=0.
$$
\end{lemma}
\begin{proof}
The sets $F_{k}$ in \eqref{45} increase with $k$, and their union is $\{f<\infty\}$, whose complement is negligible. Therefore, for every $z\in \mathbb{R}$, denoting by $J_{z}$ the open interval with endpoints $0$ and $z$, by $\eqref{0.3}_{2}$ we have
$$
\snr{z-T_{k}^{f}(z)}=\mathcal{L}^{1}(J_{z}\setminus F_{k})\to \mathcal{L}^{1}(J_{z}\cap \{f=\infty\})=0
$$
as $k\to \infty$. This means that $w_{k}\to w$ everywhere in $\mathbb{R}^{n}$. On the other hand, $\eqref{0.4}_{1}$ and $\eqref{47}_{1}$ imply that $w_{k}\in W^{s,p}(\Omega)$ and that $\mathcal{P}(w_{k};\Omega)\le \mathcal{P}(w;\Omega)$, while $\eqref{0.4}_{2}$ and $\eqref{47}_{2}$ give
$$
\snr{w_{k}-w}^{p}\le \snr{w}^{p}\qquad \mbox{and}\qquad H\left(x,y;(w_{k}-w)(x),(w_{k}-w)(y)\right)\le H(x,y;w(x),w(y)),
$$
with $H(\cdot)$ being defined in \eqref{7}. Lebesgue's dominated convergence theorem then yields \eqref{20}, and \eqref{49} when $\mathcal{P}(w;\Omega)<\infty$.
\end{proof}
\subsection{H\"older truncation in the superdimensional case}
We now come to the main result of this section, which is a fractional version of the approximation argument in \cite[Lemma 1.1]{ho26}. To gain the improved H\"older exponent in \eqref{20.1}, we estimate the fractional energy of the approximating maps on a ball in terms of their oscillation on the same ball, cf. \cite[Proposition 5.1]{ho26}. This is achieved by truncating $w$ relatively to a function measuring how much fractional energy of $w$ concentrates on its level sets.
\begin{proposition}\label{p.2}
Let $s\in (0,1)$ and $p>1$ be such that $sp>n$, and let $w\colon\mathbb{R}^{n}\to\mathbb{R}$ be a measurable map such that $w\in W^{s,p}(\Omega)$. Define
\eqn{50}
$$
\mathbb{R}\ni \lambda\mapsto W(\lambda):=\iint_{\Omega\times\Omega}\mathds{1}_{I_{w}(x,y)}(\lambda) \frac{\snr{w(x)-w(y)}^{p-1}}{\snr{x-y}^{n+sp}} \dx\dy
$$
and, for $k>0$, let $w_{k}:=T_{k}^{W}(w)$ be the truncation of $w$ relative to $W$, at level $k$, in the sense of Definition \ref{d.1}. Then
\eqn{similare}
$$
\int_{\mathbb{R}}W(\lambda)\d\lambda=[w]_{s,p;\Omega}^{p}
$$
and the following holds:
\begin{itemize}
    \item[(i)] For all $x,y\in \mathbb{R}^{n}$ it is $\snr{w_{k}(x)}\le \snr{w(x)}$ and $\snr{w_{k}(x)-w_{k}(y)}\le \snr{w(x)-w(y)}$, and
    \eqn{41}
    $$
    \nr{w_{k}-w}_{L^{\infty}(\mathbb{R}^{n})}\le \frac{[w]_{s,p;\Omega}^{p}}{k}.
    $$
    \item[(ii)] Whenever $B_{\rr}(x_{0})\Subset \Omega$ is a ball, we have
    \eqn{0.6}
    $$
    [w_{k}]_{s,p;B_{\rr}(x_{0})}^{p}\le k\osc_{B_{\rr}(x_{0})}w_{k}\qquad \mbox{and}\qquad \osc_{B_{\rr}(x_{0})}w_{k}\le ck^{1/(p-1)}\rr^{\gamma_{*}},
    $$
    with $\gamma_{*}$ as in \eqref{20.1} and $c\equiv c(n,s,p)$. In particular, $w_{k}\in W^{s,p}(\Omega)\cap C^{0,\gamma_{*}}_{\loc}(\Omega)$ and, when $\Omega=\mathbb{R}^{n}$, it holds that
    \eqn{42}
    $$
    [w_{k}]_{0,\gamma_{*};\mathbb{R}^{n}}\le ck^{1/(p-1)}.
    $$
    \item[(iii)] As $k\to \infty$, we have $\nr{w_{k}-w}_{W^{s,p}(\Omega)}\to 0$ and, if $\mathcal{P}(w;\Omega)<\infty$, also $\mathcal{P}(w_{k}-w;\Omega)\to 0$.
\end{itemize}
\end{proposition}
\begin{proof}
For the ease of the reader we split the proof in four steps. As $sp>n$, according to the convention established in Section \ref{sec.pre}, we take $w$ continuous in $\Omega$.
\subsubsection*{Step 1: Energy concentration on level sets} The function $(\lambda,x,y)\mapsto \mathds{1}_{I_{w}(x,y)}(\lambda)$ is the indicator of the set of those $(\lambda,x,y)\in \mathbb{R}\times \mathbb{R}^{n}\times \mathbb{R}^{n}$ such that $\min\{w(x),w(y)\}<\lambda<\max\{w(x),w(y)\}$, which is measurable. By Tonelli's theorem, the function $W$ in \eqref{50} is therefore measurable, with values in $[0,\infty]$. Observe that, by symmetry, it can be written as
$$
W(\lambda)=2\int_{\{x\in\Omega\colon w(x)<\lambda\}}
\int_{\{y\in\Omega\colon w(y)>\lambda\}}
\frac{\snr{w(x)-w(y)}^{p-1}}{\snr{x-y}^{n+sp}}\dy\dx.
$$
In other words, $W(\lambda)$ measures the concentration of the fractional energy of $w$ on the level set $\{w=\lambda\}$, as it accounts for the interaction between the sublevel and the superlevel set that this last one separates. In the following it will be convenient to write
\eqn{0.2}
$$
\snr{w(x)-w(y)}^{p}=\snr{w(x)-w(y)}^{p-1}\mathcal{L}^{1}(I_{w}(x,y))=\int_{\mathbb{R}}\snr{w(x)-w(y)}^{p-1}\mathds{1}_{I_{w}(x,y)}(\lambda)\d\lambda,
$$
that holds for all $x,y\in \mathbb{R}^{n}$. By \eqref{0.2} and Tonelli's theorem we then have
\begin{eqnarray*}
\int_{\mathbb{R}}W(\lambda)\d\lambda
&=&\iint_{\Omega\times\Omega}
\frac{\snr{w(x)-w(y)}^{p-1}}{\snr{x-y}^{n+sp}}
\left(
\int_{\mathbb{R}}\mathds{1}_{I_{w}(x,y)}(\lambda)\d\lambda
\right)
\dx\dy\nonumber \\
&=&\iint_{\Omega\times\Omega}
\frac{\snr{w(x)-w(y)}^{p}}{\snr{x-y}^{n+sp}}
\dx\dy=[w]_{s,p;\Omega}^{p},
\end{eqnarray*}
that is \eqref{similare}. This identity, together with Chebyshev's inequality, yields
\eqn{0.1}
$$
 \mathcal{L}^{1}\left(\{\lambda\in \mathbb{R}\colon W(\lambda)>k\}\right)\le \frac{[w]_{s,p;\Omega}^{p}}{k}\qquad \mbox{for every} \ \ k>0.
 $$
\subsubsection*{Step 2: Proof of (i)} With the notation of Definition \ref{d.1}, it is $w_{k}=T_{k}^{W}(w)$ and the set of levels where truncation does not act is $W_{k}:=\{\lambda\in\mathbb{R}\colon W(\lambda)\le k\}$. The first two inequalities in \emph{(i)} are therefore contained in $\eqref{0.4}_{1}$ and $\eqref{47}_{1}$. Moreover, by $\eqref{47}_{2}$ and \eqref{0.1}, for every $x\in \mathbb{R}^{n}$ we have
$$
\snr{w_{k}(x)-w(x)}\le \mathcal{L}^{1}(\mathbb{R}\setminus W_{k})\le \frac{[w]_{s,p;\Omega}^{p}}{k},
$$
and \eqref{41} follows taking the supremum with respect to $x\in \mathbb{R}^{n}$.
\subsubsection*{Step 3: Proof of (ii)} Let us fix a ball $B_{\rr}(x_{0})\Subset\Omega$. As $w$ is continuous on the closure of $B_{\rr}(x_{0})$, it is bounded on $B_{\rr}(x_{0})$ and we can consider the interval
$$I_{w;\rr}:=\Big(\inf_{B_{\rr}(x_{0})}w,\sup_{B_{\rr}(x_{0})}w\Big).$$
Note that $I_{w}(x,y)\subset I_{w;\rr}$ holds whenever $x,y\in B_{\rr}(x_{0})$. Using $\eqref{0.4}_{1}$ twice, for all $x,y\in B_{\rr}(x_{0})$ we have
\begin{eqnarray*}
\snr{w_{k}(x)-w_{k}(y)}^{p}&=&\snr{w_{k}(x)-w_{k}(y)}^{p-1}\mathcal{L}^{1}(I_{w}(x,y)\cap W_{k})\nonumber \\
&\le&\snr{w(x)-w(y)}^{p-1}\int_{I_{w;\rr}\cap W_{k}}\mathds{1}_{I_{w}(x,y)}(\lambda)\d\lambda.
\end{eqnarray*}
We divide the above inequality by $\snr{x-y}^{n+sp}$ and integrate over $B_{\rr}(x_{0})\times B_{\rr}(x_{0})$. Using again Tonelli's theorem, the very definition of $W_{k}$ and \eqref{48}, we find
\begin{eqnarray}\label{51}
[w_{k}]_{s,p;B_{\rr}(x_{0})}^{p}&\le &\int_{I_{w;\rr}\cap W_{k}}\left(\iint_{B_{\rr}(x_{0})\times B_{\rr}(x_{0})}\mathds{1}_{I_{w}(x,y)}(\lambda)\frac{\snr{w(x)-w(y)}^{p-1}}{\snr{x-y}^{n+sp}}\dx\dy\right)\d\lambda\nonumber \\
&\le&\int_{I_{w;\rr}\cap W_{k}}W(\lambda)\d\lambda\le k\mathcal{L}^{1}(I_{w;\rr}\cap W_{k})=k\osc_{B_{\rr}(x_{0})}w_{k}.
\end{eqnarray}
This is the first inequality in \eqref{0.6}. Since $w_{k}\in W^{s,p}(\Omega)$ by $\eqref{0.4}_{1}$ and $\eqref{47}_{1}$, and $w_{k}$ is continuous in $\Omega$, we can apply \eqref{29} to $w_{k}$. This and \eqref{51} give
\eqn{0.5}
$$
\Big(\osc_{B_{\rr}(x_{0})}w_{k}\Big)^{p}\le c\rr^{sp-n}[w_{k}]_{s,p;B_{\rr}(x_{0})}^{p}\le ck\rr^{sp-n}\osc_{B_{\rr}(x_{0})}w_{k},
$$
with $c\equiv c(n,s,p)$. Recalling \eqref{20.1}, this implies the second inequality in \eqref{0.6}, which is trivial when $\osc_{B_{\rr}(x_{0})}w_{k}=0$. Next, let $\Omega'\Subset \Omega$ be an open subset and set $d:=\dist(\Omega',\mathbb{R}^{n}\setminus \Omega)\in (0,\infty]$. If $x,y\in \Omega'$ are such that $\snr{x-y}<d$, then for every $\rr\in (\snr{x-y},d)$ we have $y\in B_{\rr}(x)\Subset \Omega$, so that $\eqref{0.6}_{2}$ gives $\snr{w_{k}(x)-w_{k}(y)}\le ck^{1/(p-1)}\rr^{\gamma_{*}}$. Letting $\rr\to \snr{x-y}$ we conclude with
\eqn{52}
$$
\snr{w_{k}(x)-w_{k}(y)}\le ck^{1/(p-1)}\snr{x-y}^{\gamma_{*}}\qquad \mbox{for all} \ \ x,y\in \Omega' \ \ \mbox{such that} \ \ \snr{x-y}<d,
$$
with $c\equiv c(n,s,p)$. When $\Omega=\mathbb{R}^{n}$ it is $d=\infty$, and \eqref{52} is \eqref{42}. In the general case, if $x,y\in \Omega'$ are such that $\snr{x-y}\ge d$, then we simply estimate $\snr{w_{k}(x)-w_{k}(y)}\le 2d^{-\gamma_{*}}\nr{w}_{L^{\infty}(\Omega')}\snr{x-y}^{\gamma_{*}}$, by means of $\eqref{47}_{1}$. As $w$ is bounded on $\Omega'$, this and \eqref{52} imply that $w_{k}\in C^{0,\gamma_{*}}(\Omega')$, and therefore $w_{k}\in C^{0,\gamma_{*}}_{\loc}(\Omega)$.
\subsubsection*{Step 4: Proof of (iii)} By \eqref{similare} it is $W\in L^{1}(\mathbb{R})$, therefore $W$ is finite a.e., and the assertion follows from Lemma \ref{l.8}.
\end{proof}
\begin{proof}[Proof of Theorem \ref{t.3}]
It is sufficient to apply Proposition \ref{p.2} with $\Omega=\mathbb{R}^{n}$. The only thing to remark is that $w_{k}$ is bounded, as required by the definition of $C^{0,\gamma_{*}}(\mathbb{R}^{n})$. This is a consequence of $\snr{w_{k}}\le \snr{w}$ and of the boundedness of $w$. This last fact follows, in turn, from \eqref{29} applied on balls with radius one, as $w\in W^{s,p}(\mathbb{R}^{n})$.
\end{proof}
\begin{remark}[Truncations in the target vs truncations in the domain]\label{r.truncation}
The approximation procedure described in Proposition \ref{p.2} is related to
the H\"older truncation technique used in
\cite[Section 6.1]{dmn26}. While the latter relies on the selection of
suitable subsets of the domain via sharp fractional maximal operators,
the construction in Proposition \ref{p.2} amounts to selecting suitable
subsets of the target space, according to the distribution of the
fractional energy of $w$. There is in fact a direct connection between the two approaches. To see this, with $w$ and $W$ being as in Proposition \ref{p.2}, let us recall the definition of the sharp fractional maximal
operator, cf.~\cite[Section 3.5]{dmn26}, that is
$$
M_{r}^{\#,\gamma}(w;x):=
\sup_{0<\rr\leq r}
\rr^{-\gamma}
\dashint_{B_{\rr}(x)}
\snr{w-(w)_{B_{\rr}(x)}}\dy,
\qquad \gamma\in(0,1).
$$
Moreover, we denote by $\mathcal{M}$ the one-dimensional, uncentered
Hardy-Littlewood maximal operator, i.e.,
$$
\mathcal{M}W(\lambda):=
\sup_{I\ni\lambda}\, \dashint_{I}W(\tau)\d\tau,
$$
where the supremum is taken over all bounded intervals $I$ of positive
length containing $\lambda$. We claim that
\begin{equation}\label{eq.maximal}
\left[M_{r}^{\#,\gamma_{*}}(w;x)\right]^{p-1}
\leq c\,\mathcal{M}W(w(x))
\end{equation}
holds whenever $B_{r}(x)\Subset\Omega$, where $c\equiv c(n,s,p)$ and
$\gamma_{*}$ is defined in \eqref{20.1}. Indeed, fix $0<\rr\leq r$ and consider the closed interval
$$
\bar{I}_{w;\rr}:=
\Big[\inf_{B_{\rr}(x)}w,\sup_{B_{\rr}(x)}w\Big].
$$
Assuming without loss of generality that
$\osc_{B_{\rr}(x)}w>0$, by \eqref{0.2}, Tonelli's theorem and the fact that
$w(x)\in \bar{I}_{w;\rr}$, we estimate
$$
[w]_{s,p;B_{\rr}(x)}^{p}
\leq \int_{\bar{I}_{w;\rr}}W(\lambda)\d\lambda=\mathcal{L}^{1}(\bar{I}_{w;\rr})
\dashint_{\bar{I}_{w;\rr}}W(\lambda)\d\lambda\leq \osc_{B_{\rr}(x)}w\,\mathcal{M}W(w(x)).
$$
Inequality \eqref{29} then yields
$$
\Big(\osc_{B_{\rr}(x)}w\Big)^{p}
\leq c\rr^{sp-n}[w]_{s,p;B_{\rr}(x)}^{p}\leq c\rr^{sp-n}\osc_{B_{\rr}(x)}w\,
\mathcal{M}W(w(x)),
$$
so that
$$
\sup_{0<\rr\leq r}
\frac{\osc_{B_{\rr}(x)}w}{\rr^{\gamma_{*}}}
\leq c\left[\mathcal{M}W(w(x))\right]^{1/(p-1)},
$$
which implies \eqref{eq.maximal}. In particular, setting
$\Omega_{r}:=\{x\in\Omega\colon B_{r}(x)\Subset\Omega\}$
and
$$
E_{\lambda}:=
\{x\in\Omega_{r}\colon
M_{r}^{\#,\gamma_{*}}(w;x)>\lambda\},
\qquad \lambda>0,
$$
by \eqref{eq.maximal} we have
$$
w(E_{\lambda})\subset
\{\tau\in\mathbb{R}\colon
\mathcal{M}W(\tau)>c^{-1}\lambda^{p-1}\}.
$$
Note that $w(E_{\lambda})$ is a Borel set. Indeed, $E_{\lambda}$ is open, by the lower semicontinuity of $x\mapsto M_{r}^{\#,\gamma_{*}}(w;x)$ on the open set $\Omega_{r}$, and $w$ is continuous, so that $w(E_{\lambda})$ is a countable union of compact sets. By the weak $(1,1)$-estimate for the Hardy-Littlewood maximal
operator and \eqref{similare}, we finally obtain
\begin{equation}
\mathcal{L}^{1}(w(E_{\lambda}))
\leq \frac{c}{\lambda^{p-1}}
\nr{W}_{L^{1}(\mathbb{R})}
=\frac{c}{\lambda^{p-1}}[w]_{s,p;\Omega}^{p}.
\end{equation}
Summarizing, the exceptional set $E_{\lambda}$ arising in
truncations in the domain is mapped by $w$ into a set of
levels of small measure, on which $W$ is large in an averaged
sense. This is precisely where the connection with the
truncation in the target space lies. Indeed, in Proposition
\ref{p.2} we remove those levels at which $W$ itself is large,
while here the corresponding information is available in
terms of its maximal function $\mathcal{M}W$.
\end{remark}
\section{Smoothing}\label{sec.smooth}
\noindent In this section we study the way mollification interacts with the two phases of the energy in \eqref{0}. We consider two procedures. The first is the mollification with squeezing from \cite[Section 5]{bgs22}, that is designed to preserve boundary data and will be used in the proof of Theorem \ref{t.1}. The second is the usual mollification, that will be used in the interior, for the proof of Theorem \ref{t.2}.
\subsection{Mollification with squeezing} For $\varepsilon\in (0,2^{-10})$, $x\in \mathbb{R}^{n}$ and $w\in L^{1}_{\loc}(\mathbb{R}^{n})$, we set
\eqn{12}
$$
x_{\varepsilon}:=\frac{x}{1-2\varepsilon},\qquad \quad
\underline{w}^{\varepsilon}(x):=\int_{\mathbb{R}^{n}}w\left(x_{\varepsilon}-z\right)\eta_{\varepsilon}(z)\dz.
$$
In other words, $\underline{w}^{\varepsilon}$ is obtained by first mollifying $w$ at scale $\varepsilon$, and then by squeezing the outcome towards the origin by a factor $1-2\varepsilon$. In this way maps vanishing outside $B_{1}$ become compactly supported in $B_{1}$, cf. \cite[Lemma 5.2]{bgs22}. We shall use the same device on functions of two variables, with the mollification acting along the diagonal only. Namely, with $F\colon \mathbb{R}^{n}\times \mathbb{R}^{n}\to \mathbb{R}$ being a measurable function, we define
\eqn{53}
$$
\underline{F}^{\varepsilon}(x,y):=\int_{\mathbb{R}^{n}}F\left(x_{\varepsilon}-z,y_{\varepsilon}-z\right)\eta_{\varepsilon}(z)\dz
$$
for all those points $(x,y)\in \mathbb{R}^{n}\times \mathbb{R}^{n}$ such that the integral on the right-hand side is absolutely convergent. The reason for this choice is the following: with $P(\cdot)$ as in \eqref{23}, whenever $w\in L^{1}_{\loc}(\mathbb{R}^{n})$ and $x\not =y$, we have
\eqn{54}
$$
P(\underline{w}^{\varepsilon};x,y)=\frac{1}{(1-2\varepsilon)^{s+n/p}}\int_{\mathbb{R}^{n}}P(w;x_{\varepsilon}-z,y_{\varepsilon}-z)\eta_{\varepsilon}(z)\dz=\frac{\underline{P(w;\cdot)}^{\varepsilon}(x,y)}{(1-2\varepsilon)^{s+n/p}}.
$$
This follows from \eqref{12}, since $\snr{x-y}=(1-2\varepsilon)\snr{(x_{\varepsilon}-z)-(y_{\varepsilon}-z)}$ for every $z\in \mathbb{R}^{n}$. The basic properties of the above operators are collected in the next lemma.
\begin{lemma}\label{l.9}
Let $\varepsilon\in (0,2^{-10})$ and $w\in L^{1}_{\loc}(\mathbb{R}^{n})$.
\begin{itemize}
\item[(i)] $\underline{w}^{\varepsilon}\in C^{\infty}(\mathbb{R}^{n})$ and $\underline{w}^{\varepsilon}\to w$ a.e. in $\mathbb{R}^{n}$ as $\varepsilon\to 0$.
\item[(ii)] If $w=0$ a.e. in $\mathbb{R}^{n}\setminus B_{1}$, then $\underline{w}^{\varepsilon}=0$ in $\mathbb{R}^{n}\setminus B_{1-\varepsilon}$, and therefore $\underline{w}^{\varepsilon}\in C^{\infty}_{0}(B_{1})$.
\item[(iii)] For every $\gamma\in (0,1]$ it holds that
\eqn{55}
$$
\nr{\underline{w}^{\varepsilon}}_{L^{\infty}(\mathbb{R}^{n})}\le \nr{w}_{L^{\infty}(\mathbb{R}^{n})}\qquad \mbox{and}\qquad [\underline{w}^{\varepsilon}]_{0,\gamma;\mathbb{R}^{n}}\le 2[w]_{0,\gamma;\mathbb{R}^{n}}.
$$
\item[(iv)] If $F\in L^{m}(\mathbb{R}^{n}\times \mathbb{R}^{n})$ for some $m\in [1,\infty)$, then $\underline{F}^{\varepsilon}$ is defined a.e., and
\eqn{56}
$$
\nr{\underline{F}^{\varepsilon}}_{L^{m}(\mathbb{R}^{n}\times \mathbb{R}^{n})}\le (1-2\varepsilon)^{2n/m}\nr{F}_{L^{m}(\mathbb{R}^{n}\times \mathbb{R}^{n})},\qquad \quad \underline{F}^{\varepsilon}\to_{\varepsilon\to 0} F \ \ \mbox{strongly in} \ \ L^{m}(\mathbb{R}^{n}\times \mathbb{R}^{n}).
$$
Similarly, if $w\in L^{m}(\mathbb{R}^{n})$, then $\underline{w}^{\varepsilon}\to w$ strongly in $L^{m}(\mathbb{R}^{n})$.
\item[(v)] If $w\in W^{s,p}(\mathbb{R}^{n})$, then $[\underline{w}^{\varepsilon}]_{s,p;\mathbb{R}^{n}}\le 2[w]_{s,p;\mathbb{R}^{n}}$ and $\underline{w}^{\varepsilon}\to w$ strongly in $W^{s,p}(\mathbb{R}^{n})$. In particular
\eqn{57}
$$
\snr{P(\underline{w}^{\varepsilon};\cdot)}^{p}\to_{\varepsilon\to 0} \snr{P(w;\cdot)}^{p}\qquad \mbox{strongly in} \ \ L^{1}(\mathbb{R}^{n}\times \mathbb{R}^{n}).
$$
\end{itemize}
\end{lemma}
\begin{proof}
The smoothness of $\underline{w}^{\varepsilon}$ is a standard property of convolutions. As for the convergence, let $x$ be a Lebesgue point of $w$. If $z\in B_{\varepsilon}$, then $\snr{x_{\varepsilon}-z-x}\le 2\varepsilon\snr{x}/(1-2\varepsilon)+\varepsilon\le (3\snr{x}+1)\varepsilon=:r_{\varepsilon}$, therefore
$$
\snr{\underline{w}^{\varepsilon}(x)-w(x)}\le \int_{B_{\varepsilon}}\snr{w(x_{\varepsilon}-z)-w(x)}\eta_{\varepsilon}(z)\dz\le \omega_{n}(3\snr{x}+1)^{n}\nr{\eta}_{L^{\infty}(\mathbb{R}^{n})}\dashint_{B_{r_{\varepsilon}}(x)}\snr{w(\ti{x})-w(x)}\,{\rm d}\ti{x},
$$
and the right-hand side vanishes when $\varepsilon\to 0$. This proves \emph{(i)}. For \emph{(ii)}, observe that if $\snr{x}\ge 1-\varepsilon$ and $z\in B_{\varepsilon}$, then
$$\snr{x_{\varepsilon}-z}>\frac{1-\varepsilon}{1-2\varepsilon}-\varepsilon=1+\frac{2\varepsilon^{2}}{1-2\varepsilon}>1,$$
so that the integrand in \eqref{12} vanishes for a.e. $z\in B_{\varepsilon}$. Next, the first inequality in \eqref{55} is obvious, and the second follows from
$$
\snr{\underline{w}^{\varepsilon}(x)-\underline{w}^{\varepsilon}(y)}\le \int_{B_{\varepsilon}}\snr{w(x_{\varepsilon}-z)-w(y_{\varepsilon}-z)}\eta_{\varepsilon}(z)\dz\le [w]_{0,\gamma;\mathbb{R}^{n}}\snr{x_{\varepsilon}-y_{\varepsilon}}^{\gamma}\le 2[w]_{0,\gamma;\mathbb{R}^{n}}\snr{x-y}^{\gamma},
$$
that is \emph{(iii)}. As for \emph{(iv)}, Minkowski's integral inequality and a change of variables give that $\underline{F}^{\varepsilon}$ is defined a.e. and that the inequality in \eqref{56} holds. In the same way we find
$$
\nr{\underline{F}^{\varepsilon}-F}_{L^{m}(\mathbb{R}^{n}\times \mathbb{R}^{n})}\le \sup_{z\in B_{\varepsilon}}\, \left(\iint_{\mathbb{R}^{n}\times \mathbb{R}^{n}}\snr{F(x_{\varepsilon}-z,y_{\varepsilon}-z)-F(x,y)}^{m}\dx\dy\right)^{1/m},
$$
and the right-hand side vanishes as $\varepsilon\to 0$ by Lemma \ref{l.0}, applied with $N=2n$, $\delta=2\varepsilon$ and $\xi=(z,z)$. The case of functions of one variable is completely analogous. Finally, we prove \emph{(v)}. By \eqref{54} and \eqref{56}, used with $F\equiv P(w;\cdot)\in L^{p}(\mathbb{R}^{n}\times \mathbb{R}^{n})$, we have
$$
[\underline{w}^{\varepsilon}]_{s,p;\mathbb{R}^{n}}=\nr{P(\underline{w}^{\varepsilon};\cdot)}_{L^{p}(\mathbb{R}^{n}\times \mathbb{R}^{n})}\le (1-2\varepsilon)^{n/p-s}[w]_{s,p;\mathbb{R}^{n}}\le 2[w]_{s,p;\mathbb{R}^{n}}
$$
and $P(\underline{w}^{\varepsilon};\cdot)\to P(w;\cdot)$ strongly in $L^{p}(\mathbb{R}^{n}\times \mathbb{R}^{n})$, that is, $[\underline{w}^{\varepsilon}-w]_{s,p;\mathbb{R}^{n}}\to 0$. Together with \emph{(iv)}, this gives that $\underline{w}^{\varepsilon}\to w$ strongly in $W^{s,p}(\mathbb{R}^{n})$. Finally, \eqref{57} follows from the strong convergence of $P(\underline{w}^{\varepsilon};\cdot)$ in $L^{p}$, via the elementary inequality $\snr{\snr{\tau_{1}}^{p}-\snr{\tau_{2}}^{p}}\le p\snr{\tau_{1}-\tau_{2}}(\snr{\tau_{1}}^{p-1}+\snr{\tau_{2}}^{p-1})$, that holds whenever $\tau_{1},\tau_{2}\in \mathbb{R}$, and H\"older's inequality.
\end{proof}
\subsection{Quantitative estimates} In the rest of the section we shall deal with maps $w$ which are either bounded, when $sp\le n$, or H\"older continuous with some exponent $\gamma$, when $sp>n$. In this last case $\gamma$ is a fixed number such that
\eqn{58}
$$
s-\frac{n}{p}\le \gamma\le \gamma_{*},
$$
where $\gamma_{*}$ has been defined in \eqref{20.1}. Accordingly, with $V\subset \mathbb{R}^{n}$ being a subset, we denote
\eqn{13}
 $$
    \vartheta:=\begin{cases}
        \displaystyle
        \ tq-sp\quad &\mbox{if} \ \ sp\le n\vspace{1.5mm}\\
        \displaystyle
        \ tq-sp-(q-p)\gamma\quad &\mbox{if} \ \ sp>n,
    \end{cases}\qquad \quad \tx{A}(w;V):=\begin{cases}
        \displaystyle
        \ \nr{w}_{L^{\infty}(V)}\quad &\mbox{if} \ \ sp\le n\vspace{1.5mm}\\
        \displaystyle
        \ [w]_{0,\gamma;V}\quad &\mbox{if} \ \ sp>n,
    \end{cases}
    $$
and we abbreviate $\tx{A}(w)\equiv \tx{A}(w;\mathbb{R}^{n})$. Observe that $\gamma_{*}<s$ if $sp>n$, as $s-\gamma_{*}=(n-s)/(p-1)$. Thus $\eqref{0}_{2}$ implies that
\eqn{59}
$$
tq-sp\ge 0\qquad \mbox{and}\qquad tq-sp-(q-p)\gamma=q(t-s)+(q-p)(s-\gamma)\ge 0,
$$
that is, $\vartheta\ge 0$ in any case. Moreover, by \eqref{5} we have
\eqn{60}
$$
\vartheta\le \alpha \qquad \mbox{provided} \ \ \gamma=\gamma_{*} \ \ \mbox{when} \ \ sp>n.
$$
We shall also need to quantify the amount of the $(s,p)$-energy of $w$ which is located close to the diagonal. For this, with $\varepsilon>0$ we set
\eqn{61}
$$
\tx{N}_{\varepsilon}(w;V):=\iint_{(V\times V)\cap\{\snr{x-y}<\varepsilon\}}\frac{\snr{w(x)-w(y)}^{p}}{\snr{x-y}^{n+sp}}\dx\dy,\qquad \quad \tx{N}_{\varepsilon}(w)\equiv \tx{N}_{\varepsilon}(w;\mathbb{R}^{n}).
$$
By Lebesgue's dominated convergence theorem, it is
\eqn{62}
$$
\tx{N}_{\varepsilon}(w;V)\le [w]_{s,p;V}^{p}\qquad \mbox{and}\qquad \lim_{\varepsilon\to 0}\, \tx{N}_{\varepsilon}(w;V)=0\quad \mbox{whenever} \ \ [w]_{s,p;V}<\infty,
$$
since the sets $\{\snr{x-y}<\varepsilon\}$ shrink to the diagonal of $\mathbb{R}^{n}\times \mathbb{R}^{n}$, which is negligible. We start with a general inequality allowing to bound $(t,q)$-difference quotients near the diagonal.
\begin{lemma}\label{l.10}
Let $U\subset \mathbb{R}^{n}$ be an open subset, $\varepsilon>0$, and $v\in C^{1}(U+B_{\varepsilon})$. Then
\eqn{63}
$$
\iint_{(U\times U)\cap\{\snr{x-y}<\varepsilon\}}\frac{\snr{v(x)-v(y)}^{q}}{\snr{x-y}^{n+tq}}\dx\dy\le \frac{n\omega_{n}\varepsilon^{q(1-t)}}{q(1-t)}\nr{Dv}_{L^{\infty}(U+B_{\varepsilon})}^{q-p}\nr{Dv}_{L^{p}(U+B_{\varepsilon})}^{p}.
$$
\end{lemma}
\begin{proof}
If $x,y\in U$ are such that $\snr{x-y}<\varepsilon$, then the segment joining $x$ and $y$ is contained in $U+B_{\varepsilon}$, and the mean value theorem and Jensen's inequality give
$$
\snr{v(x)-v(y)}^{q}\le \snr{x-y}^{q}\int_{0}^{1}\snr{Dv(y+\lambda(x-y))}^{q}\d\lambda.
$$
We divide by $\snr{x-y}^{n+tq}$, integrate, and change variables by letting $h:=x-y$. Using also Tonelli's theorem, and that $y+\lambda h\in U+B_{\varepsilon}$ whenever $y\in U$, $h\in B_{\varepsilon}$ and $\lambda\in [0,1]$, we find
\begin{eqnarray*}
\iint_{(U\times U)\cap\{\snr{x-y}<\varepsilon\}}\frac{\snr{v(x)-v(y)}^{q}}{\snr{x-y}^{n+tq}}\dx\dy&\le& \int_{B_{\varepsilon}}\int_{0}^{1}\left(\int_{U}\snr{Dv(y+\lambda h)}^{q}\dy\right)\d\lambda\frac{{\rm d}h}{\snr{h}^{n-q(1-t)}}\nonumber \\
&\le&\nr{Dv}_{L^{q}(U+B_{\varepsilon})}^{q}\int_{B_{\varepsilon}}\frac{{\rm d}h}{\snr{h}^{n-q(1-t)}}\\
&=&\frac{n\omega_{n}\varepsilon^{q(1-t)}}{q(1-t)}\nr{Dv}_{L^{q}(U+B_{\varepsilon})}^{q}
\end{eqnarray*}
and \eqref{63} follows as $q\ge p$.
\end{proof}
\noindent Next, the main estimates of this section.
\begin{proposition}\label{p.1}
Let $w\in W^{s,p}(\mathbb{R}^{n})$ and $\varepsilon\in (0,2^{-10})$. If $sp\le n$, assume that $w\in L^{\infty}(\mathbb{R}^{n})$; if $sp>n$, assume that $w\in C^{0,\gamma}(\mathbb{R}^{n})$ with $\gamma$ being as in \eqref{58}. Then
\eqn{9}
$$
\begin{cases}
    \displaystyle
    \ \nr{D\underline{w}^{\varepsilon}}_{L^{\infty}(\mathbb{R}^{n})}\le c\varepsilon^{-1}\nr{w}_{L^{\infty}(\mathbb{R}^{n})}\quad &\mbox{if} \ \ sp\le n\vspace{1.5mm}\\
    \displaystyle
    \ \nr{D\underline{w}^{\varepsilon}}_{L^{\infty}(\mathbb{R}^{n})}\le c\varepsilon^{\gamma-1}[w]_{0,\gamma;\mathbb{R}^{n}}\quad &\mbox{if} \ \ sp>n
\end{cases}
$$
hold with $c\equiv c(n)$. In any case, with $\tx{N}_{\varepsilon}(\cdot)$ as in \eqref{61}, it holds that
\eqn{10}
$$
\nr{D\underline{w}^{\varepsilon}}_{L^{p}(\mathbb{R}^{n})}^{p}\le c\varepsilon^{-p(1-s)}\tx{N}_{\varepsilon}(w)
$$
with $c\equiv c(n,p)$. Finally, with $\vartheta$ and $\tx{A}(\cdot)$ as in \eqref{13}, we have
\eqn{64}
$$
\iint_{\{\snr{x-y}<\varepsilon\}}\frac{\snr{\underline{w}^{\varepsilon}(x)-\underline{w}^{\varepsilon}(y)}^{q}}{\snr{x-y}^{n+tq}}\dx\dy\le c\varepsilon^{-\vartheta}\tx{A}(w)^{q-p}\tx{N}_{\varepsilon}(w)
$$
with $c\equiv c(n,p,q,t)$, and
\eqn{65}
$$
\frac{\snr{\underline{w}^{\varepsilon}(x)-\underline{w}^{\varepsilon}(y)}^{q}}{\snr{x-y}^{n+tq}}\le 2^{q-p}\varepsilon^{-\vartheta}\tx{A}(w)^{q-p}\, \frac{\snr{\underline{w}^{\varepsilon}(x)-\underline{w}^{\varepsilon}(y)}^{p}}{\snr{x-y}^{n+sp}}\qquad \mbox{whenever} \ \ \snr{x-y}\ge \varepsilon.
$$
In particular, it holds that
\eqn{11}
$$
 [\underline{w}^{\varepsilon}]_{t,q;\mathbb{R}^{n}}^{q}\le c\varepsilon^{-\vartheta}\tx{A}(w)^{q-p}[w]_{s,p;\mathbb{R}^{n}}^{p}
$$
with $c\equiv c(n,p,q,t)$.
\end{proposition}
\begin{proof}
Differentiating under the integral sign in \eqref{12} and using that $D\eta_{\varepsilon}$ has zero average on $B_{\varepsilon}$, we have
\eqn{66}
$$
D\underline{w}^{\varepsilon}(x)=\frac{1}{1-2\varepsilon}\int_{B_{\varepsilon}}\left[w(x_{\varepsilon}-z)-\ell\right]D\eta_{\varepsilon}(z)\dz\qquad \mbox{for all} \ \ x\in \mathbb{R}^{n}, \ \ell\in \mathbb{R}.
$$
Inequalities \eqref{9} follow from \eqref{66} recalling that $\nr{D\eta_{\varepsilon}}_{L^{1}(\mathbb{R}^{n})}=\varepsilon^{-1}\nr{D\eta}_{L^{1}(\mathbb{R}^{n})}$ and by choosing $\ell=0$ when $sp\le n$, and $\ell=w(x_{\varepsilon})$ when $sp>n$, respectively. For \eqref{10}, we use \eqref{66} with $\ell=w(x_{\varepsilon})$, which is allowed for a.e. $x\in \mathbb{R}^{n}$. As $\snr{D\eta_{\varepsilon}}\le \varepsilon^{-n-1}\nr{D\eta}_{L^{\infty}(\mathbb{R}^{n})}\mathds{1}_{B_{\varepsilon}}$, by H\"older's inequality we find
\begin{eqnarray*}
\snr{D\underline{w}^{\varepsilon}(x)}^{p}&\le& c\varepsilon^{-n-p}\int_{B_{\varepsilon}}\snr{w(x_{\varepsilon}-z)-w(x_{\varepsilon})}^{p}\dz\nonumber \\
&\le&c\varepsilon^{-p(1-s)}\int_{B_{\varepsilon}}\frac{\snr{w(x_{\varepsilon}-z)-w(x_{\varepsilon})}^{p}}{\snr{z}^{n+sp}}\dz
\end{eqnarray*}
for $c\equiv c(n,p)$, where in the last line we used that $\snr{z}<\varepsilon$. Integrating over $\mathbb{R}^{n}$, and changing variables, first $x\mapsto x_{\varepsilon}$ and then $z\mapsto x_{\varepsilon}-z$, we arrive at \eqref{10}. As for \eqref{64}, we apply Lemma \ref{l.10} with $U\equiv \mathbb{R}^{n}$ and $v\equiv \underline{w}^{\varepsilon}$, and then use \eqref{9} and \eqref{10}, to get
\begin{eqnarray*}
\iint_{\{\snr{x-y}<\varepsilon\}}\frac{\snr{\underline{w}^{\varepsilon}(x)-\underline{w}^{\varepsilon}(y)}^{q}}{\snr{x-y}^{n+tq}}\dx\dy&\le& c\varepsilon^{q(1-t)}\nr{D\underline{w}^{\varepsilon}}_{L^{\infty}(\mathbb{R}^{n})}^{q-p}\nr{D\underline{w}^{\varepsilon}}_{L^{p}(\mathbb{R}^{n})}^{p}\nonumber \\
&\le&c\varepsilon^{q(1-t)-(q-p)(1-\gamma_{0})-p(1-s)}\tx{A}(w)^{q-p}\tx{N}_{\varepsilon}(w),
\end{eqnarray*}
where $\gamma_{0}:=0$ if $sp\le n$ and $\gamma_{0}:=\gamma$ if $sp>n$, and $c\equiv c(n,p,q,t)$. This is \eqref{64}, as the exponent of $\varepsilon$ in the last line equals $sp-tq+(q-p)\gamma_{0}=-\vartheta$. For \eqref{65} we argue pointwise. Let $x,y\in \mathbb{R}^{n}$ be such that $\snr{x-y}\ge \varepsilon$. When $sp\le n$, we use $\eqref{55}_{1}$ to estimate $\snr{\underline{w}^{\varepsilon}(x)-\underline{w}^{\varepsilon}(y)}\le 2\nr{w}_{L^{\infty}(\mathbb{R}^{n})}$. Recalling $\eqref{59}_{1}$ we obtain
$$
\frac{\snr{\underline{w}^{\varepsilon}(x)-\underline{w}^{\varepsilon}(y)}^{q}}{\snr{x-y}^{n+tq}}\le \frac{(2\nr{w}_{L^{\infty}(\mathbb{R}^{n})})^{q-p}}{\snr{x-y}^{tq-sp}}\frac{\snr{\underline{w}^{\varepsilon}(x)-\underline{w}^{\varepsilon}(y)}^{p}}{\snr{x-y}^{n+sp}}\le \frac{(2\nr{w}_{L^{\infty}(\mathbb{R}^{n})})^{q-p}}{\varepsilon^{tq-sp}}\frac{\snr{\underline{w}^{\varepsilon}(x)-\underline{w}^{\varepsilon}(y)}^{p}}{\snr{x-y}^{n+sp}}.
$$
When $sp>n$, we instead use $\eqref{55}_{2}$ to estimate $\snr{\underline{w}^{\varepsilon}(x)-\underline{w}^{\varepsilon}(y)}\le 2[w]_{0,\gamma;\mathbb{R}^{n}}\snr{x-y}^{\gamma}$, so that, by $\eqref{59}_{2}$, it follows that
$$
\frac{\snr{\underline{w}^{\varepsilon}(x)-\underline{w}^{\varepsilon}(y)}^{q}}{\snr{x-y}^{n+tq}}\le \frac{(2[w]_{0,\gamma;\mathbb{R}^{n}})^{q-p}}{\snr{x-y}^{tq-sp-(q-p)\gamma}}\frac{\snr{\underline{w}^{\varepsilon}(x)-\underline{w}^{\varepsilon}(y)}^{p}}{\snr{x-y}^{n+sp}}\le \frac{(2[w]_{0,\gamma;\mathbb{R}^{n}})^{q-p}}{\varepsilon^{\vartheta}}\frac{\snr{\underline{w}^{\varepsilon}(x)-\underline{w}^{\varepsilon}(y)}^{p}}{\snr{x-y}^{n+sp}}.
$$
In both cases \eqref{65} follows by the very definitions in \eqref{13}. Finally, \eqref{11} follows by integrating \eqref{65} over $\{\snr{x-y}\ge \varepsilon\}$, adding the resulting inequality to \eqref{64}, and using $\eqref{62}_{1}$ and Lemma \ref{l.9}, \emph{(v)}.
\end{proof}
\subsection{Convergence in energy} With Proposition \ref{p.1} at hand, we can prove that mollifications with squeezing converge in energy as soon as the number $\vartheta$ in \eqref{13} does not exceed $\alpha$.
\begin{proposition}\label{p.3}
Let $w\in W^{s,p}(\mathbb{R}^{n})$ be such that $w=0$ a.e. in $\mathbb{R}^{n}\setminus B_{1}$ and $\mathcal{P}(w;\mathbb{R}^{n})<\infty$. If $sp\le n$, assume that $w\in L^{\infty}(\mathbb{R}^{n})$; if $sp>n$, assume that $w\in C^{0,\gamma}(\mathbb{R}^{n})$ with $\gamma$ being as in \eqref{58}. If the number $\vartheta$ defined in \eqref{13} satisfies $\vartheta\le \alpha$, then $\underline{w}^{\varepsilon}\in C^{\infty}_{0}(B_{1})$ for every $\varepsilon\in (0,2^{-10})$, and
\eqn{8}
$$
\lim_{\varepsilon\to 0}\, \left[\nr{\underline{w}^{\varepsilon}-w}_{W^{s,p}(\mathbb{R}^{n})}+\mathcal{P}(\underline{w}^{\varepsilon}-w;\mathbb{R}^{n})\right]=0.
$$
\end{proposition}
\begin{proof}
We already know from Lemma \ref{l.9} that $\underline{w}^{\varepsilon}\in C^{\infty}_{0}(B_{1})$, that $\underline{w}^{\varepsilon}\to w$ strongly in $W^{s,p}(\mathbb{R}^{n})$ and that $\underline{w}^{\varepsilon}\to w$ a.e. in $\mathbb{R}^{n}$. In particular, with $P(\cdot)$ and $Q(\cdot)$ as in \eqref{23}, we have $P(\underline{w}^{\varepsilon};\cdot)\to P(w;\cdot)$ strongly in $L^{p}(\mathbb{R}^{n}\times \mathbb{R}^{n})$ and $Q(\underline{w}^{\varepsilon};\cdot)\to Q(w;\cdot)$ a.e. in $\mathbb{R}^{n}\times \mathbb{R}^{n}$. Recalling \eqref{24} and that $w\mapsto Q(w;\cdot)$ is linear, the proof of \eqref{8} reduces to showing that
\eqn{6}
$$
Q(\underline{w}^{\varepsilon};\cdot)\to_{\varepsilon\to 0} Q(w;\cdot) \qquad \mbox{strongly in} \ \ L^{q}(\mathbb{R}^{n}\times \mathbb{R}^{n}).
$$
In turn, by Lemma \ref{l.5}, applied along an arbitrary sequence $\varepsilon_{j}\to 0$, in order to prove \eqref{6} it suffices to find functions $g_{\varepsilon}\in L^{1}(\mathbb{R}^{n}\times \mathbb{R}^{n})$ such that
\eqn{67}
$$
\begin{cases}
\displaystyle
\ \snr{Q(\underline{w}^{\varepsilon};\cdot)}^{q}\le g_{\varepsilon} \quad \mbox{a.e. in} \ \ \mathbb{R}^{n}\times \mathbb{R}^{n}\vspace{1.5mm}\\
\displaystyle
\ g_{\varepsilon} \ \ \mbox{converges strongly in} \ \ L^{1}(\mathbb{R}^{n}\times \mathbb{R}^{n}) \ \ \mbox{as} \ \ \varepsilon\to 0.
\end{cases}
$$
To this aim, we set $G:=\snr{Q(w;\cdot)}^{q}$, so that $G\in L^{1}(\mathbb{R}^{n}\times \mathbb{R}^{n})$ as $\mathcal{P}(w;\mathbb{R}^{n})<\infty$, and treat separately long-range and short-range interactions.
\subsubsection*{Step 1: Long-range interactions} Let $(x,y)\in (\mathbb{R}^{n}\times \mathbb{R}^{n})\setminus (B_{2}\times B_{2})$. As $\underline{w}^{\varepsilon}$ vanishes outside $B_{1}$, the quantity $Q(\underline{w}^{\varepsilon};x,y)$ can be different from zero only if one of the two points belongs to $B_{1}$, and in this case the other one does not belong to $B_{2}$. By $\eqref{55}_{1}$ we therefore have
\eqn{19}
$$
\snr{Q(\underline{w}^{\varepsilon};x,y)}^{q}\le \nr{a}_{L^{\infty}(\mathbb{R}^{n}\times \mathbb{R}^{n})}\nr{w}_{L^{\infty}(\mathbb{R}^{n})}^{q}\, \frac{\mathds{1}_{B_{1}}(x)\mathds{1}_{\mathbb{R}^{n}\setminus B_{2}}(y)+\mathds{1}_{\mathbb{R}^{n}\setminus B_{2}}(x)\mathds{1}_{B_{1}}(y)}{\snr{x-y}^{n+tq}}=:g^{{\rm far}}(x,y).
$$
Recall that $w$ is bounded also when $sp>n$, being continuous and compactly supported. The function $g^{{\rm far}}$ does not depend on $\varepsilon$ and it is integrable, as $\snr{x-y}\ge 1$ whenever $x\in B_{1}$ and $y\in \mathbb{R}^{n}\setminus B_{2}$. Indeed
$$
\nr{g^{{\rm far}}}_{L^{1}(\mathbb{R}^{n}\times \mathbb{R}^{n})}\le 2\nr{a}_{L^{\infty}(\mathbb{R}^{n}\times \mathbb{R}^{n})}\nr{w}_{L^{\infty}(\mathbb{R}^{n})}^{q}\snr{B_{1}}\int_{\mathbb{R}^{n}\setminus B_{1}}\frac{\dz}{\snr{z}^{n+tq}}=\frac{2n\omega_{n}^{2}}{tq}\nr{a}_{L^{\infty}(\mathbb{R}^{n}\times \mathbb{R}^{n})}\nr{w}_{L^{\infty}(\mathbb{R}^{n})}^{q}.
$$
\subsubsection*{Step 2: Short-range interactions and frozen coefficients} We introduce the frozen coefficient
$$
B_{2}\times B_{2}\ni (x,y)\mapsto a_{{\rm i};\varepsilon}(x,y):=\inf_{z\in B_{\varepsilon}}a(x_{\varepsilon}-z,y_{\varepsilon}-z).
$$
If $x\in B_{2}$ and $z\in B_{\varepsilon}$, then $\snr{x_{\varepsilon}-z-x}\le 2\varepsilon\snr{x}/(1-2\varepsilon)+\varepsilon<6\varepsilon$. Therefore, by $\eqref{0}_{2}$, it follows that
\eqn{16}
$$
a(x,y)\le a_{{\rm i};\varepsilon}(x,y)+9[a]_{0,\alpha;\mathbb{R}^{n}\times \mathbb{R}^{n}}\varepsilon^{\alpha}\qquad \mbox{for all} \ \ (x,y)\in B_{2}\times B_{2}.
$$
On the other hand, by Jensen's inequality and the very definition of $a_{{\rm i};\varepsilon}(\cdot)$, we have
\begin{eqnarray}\label{18}
a_{{\rm i};\varepsilon}(x,y)\snr{\underline{w}^{\varepsilon}(x)-\underline{w}^{\varepsilon}(y)}^{q}&\le & a_{{\rm i};\varepsilon}(x,y)\int_{B_{\varepsilon}}\snr{w(x_{\varepsilon}-z)-w(y_{\varepsilon}-z)}^{q}\eta_{\varepsilon}(z)\dz\nonumber \\
&\le&\int_{B_{\varepsilon}}a(x_{\varepsilon}-z,y_{\varepsilon}-z)\snr{w(x_{\varepsilon}-z)-w(y_{\varepsilon}-z)}^{q}\eta_{\varepsilon}(z)\dz.
\end{eqnarray}
Dividing \eqref{18} by $\snr{x-y}^{n+tq}=(1-2\varepsilon)^{n+tq}\snr{(x_{\varepsilon}-z)-(y_{\varepsilon}-z)}^{n+tq}$ and recalling the notation in \eqref{53}, we obtain
$$
a_{{\rm i};\varepsilon}(x,y)\frac{\snr{\underline{w}^{\varepsilon}(x)-\underline{w}^{\varepsilon}(y)}^{q}}{\snr{x-y}^{n+tq}}\le \frac{\underline{G}^{\varepsilon}(x,y)}{(1-2\varepsilon)^{n+tq}}.
$$
Combining this with \eqref{16}, for all $(x,y)\in B_{2}\times B_{2}$ such that $x\not =y$ we conclude with
\eqn{17}
$$
\snr{Q(\underline{w}^{\varepsilon};x,y)}^{q}\le \frac{\underline{G}^{\varepsilon}(x,y)}{(1-2\varepsilon)^{n+tq}}+9[a]_{0,\alpha;\mathbb{R}^{n}\times \mathbb{R}^{n}}\varepsilon^{\alpha}\, \frac{\snr{\underline{w}^{\varepsilon}(x)-\underline{w}^{\varepsilon}(y)}^{q}}{\snr{x-y}^{n+tq}}.
$$
The first term on the right-hand side of \eqref{17} is harmless, as it converges to $G$ in $L^{1}(\mathbb{R}^{n}\times \mathbb{R}^{n})$ by $\eqref{56}_{2}$. The second one is the one described in \eqref{39}, and involves the $(t,q)$-difference quotients of $\underline{w}^{\varepsilon}$.
\subsubsection*{Step 3: Near and off the diagonal} We split the last term in \eqref{17} according to whether $\snr{x-y}<\varepsilon$ or not; in this last case we use \eqref{65}. Taking also \eqref{19} into account, this leads to define
\eqn{68}
$$
\begin{cases}
\displaystyle
\ g_{\varepsilon}:=\frac{\underline{G}^{\varepsilon}}{(1-2\varepsilon)^{n+tq}}+g_{\varepsilon}^{{\rm near}}+g_{\varepsilon}^{{\rm off}}+g^{{\rm far}}\vspace{2.5mm}\\
\displaystyle
\ g_{\varepsilon}^{{\rm near}}(x,y):=c_{*}\varepsilon^{\alpha}\mathds{1}_{\{\snr{x-y}<\varepsilon\}}(x,y)\, \frac{\snr{\underline{w}^{\varepsilon}(x)-\underline{w}^{\varepsilon}(y)}^{q}}{\snr{x-y}^{n+tq}}\vspace{2.5mm}\\
\displaystyle
\ g_{\varepsilon}^{{\rm off}}(x,y):=2^{q-p}c_{*}\tx{A}(w)^{q-p}\varepsilon^{\alpha-\vartheta}\snr{P(\underline{w}^{\varepsilon};x,y)}^{p},
\end{cases}
$$
where $c_{*}:=9[a]_{0,\alpha;\mathbb{R}^{n}\times \mathbb{R}^{n}}$. By \eqref{19}, \eqref{17} and \eqref{65}, inequality $\eqref{67}_{1}$ holds, and it remains to check that $g_{\varepsilon}$ converges in $L^{1}(\mathbb{R}^{n}\times \mathbb{R}^{n})$. As for the near-diagonal term, estimate \eqref{64} gives
\eqn{69}
$$
\nr{g_{\varepsilon}^{{\rm near}}}_{L^{1}(\mathbb{R}^{n}\times \mathbb{R}^{n})}\le c\varepsilon^{\alpha-\vartheta}\tx{A}(w)^{q-p}\tx{N}_{\varepsilon}(w)
$$
with $c\equiv c(\data)$. As $\vartheta\le \alpha$, the right-hand side of \eqref{69} vanishes when $\varepsilon\to 0$ by $\eqref{62}_{2}$, and this happens also in the borderline case $\vartheta=\alpha$. As for the off-diagonal term, by \eqref{57} it converges in $L^{1}(\mathbb{R}^{n}\times \mathbb{R}^{n})$ either to zero, when $\vartheta<\alpha$, or to $2^{q-p}c_{*}\tx{A}(w)^{q-p}\snr{P(w;\cdot)}^{p}$, when $\vartheta=\alpha$. Summarizing, $g_{\varepsilon}$ converges strongly in $L^{1}(\mathbb{R}^{n}\times \mathbb{R}^{n})$, so that \eqref{67} is completely verified and the proof is complete.
\end{proof}
\begin{remark}\label{r.2}
The distinction between the two cases in \eqref{13} only reflects the regularity available after truncation. Indeed, whenever $w\in C^{0,\gamma}(\mathbb{R}^{n})$ for some $\gamma\in(0,s]$, Propositions \ref{p.1} and \ref{p.3} apply irrespective of the sign of $sp-n$, upon setting $\vartheta:=tq-sp-(q-p)\gamma$, $\tx{A}(w):=[w]_{0,\gamma;\mathbb{R}^{n}}.$ In particular, under assumptions $\eqref{0}_{2}$ and \eqref{34}, the approximation property \eqref{36} of Theorem \ref{t.1} holds for every $w\in\mathcal{D}^{s,p}(u_{0};B_{1},B_{2})$ with $\mathcal{P}(w;B_{2})<\infty$ and $w-u_{0}\in C^{0,\gamma}(\mathbb{R}^{n})$, provided
$$
tq-sp-(q-p)\gamma\le\alpha,
$$
even when \eqref{5} fails. Indeed, it suffices to apply Proposition \ref{p.3} directly to $w-u_{0}$.
\end{remark}
\subsection{The interior case} We now turn to the usual mollification of $w\in L^{1}_{\loc}(\mathbb{R}^{n})$, that is,
$$
w_{\varepsilon}(x):=(w*\eta_{\varepsilon})(x)=\int_{\mathbb{R}^{n}}w(x-z)\eta_{\varepsilon}(z)\dz,\qquad \quad \varepsilon\in (0,1),
$$
and, accordingly, for measurable functions $F\colon \mathbb{R}^{n}\times \mathbb{R}^{n}\to \mathbb{R}$ we let
\eqn{70}
$$
F_{\varepsilon}(x,y):=\int_{\mathbb{R}^{n}}F(x-z,y-z)\eta_{\varepsilon}(z)\dz
$$
whenever the integral is absolutely convergent. Apart from \emph{(ii)}, the content of Lemma \ref{l.9} remains valid for these operators, with the same proof; of course no squeezing takes place now, and one formally has to replace $x_{\varepsilon},y_{\varepsilon}$ by $x,y$ and the factor $1-2\varepsilon$ by $1$ everywhere. In particular, we shall use that $w_{\varepsilon}\to w$ a.e. in $\mathbb{R}^{n}$, that
\eqn{71}
$$
\nr{F_{\varepsilon}}_{L^{m}(\mathbb{R}^{n}\times \mathbb{R}^{n})}\le \nr{F}_{L^{m}(\mathbb{R}^{n}\times \mathbb{R}^{n})}\qquad \mbox{and}\qquad F_{\varepsilon}\to_{\varepsilon\to 0}F \ \ \mbox{strongly in} \ \ L^{m}(\mathbb{R}^{n}\times \mathbb{R}^{n})
$$
hold whenever $F\in L^{m}(\mathbb{R}^{n}\times \mathbb{R}^{n})$ and $m\in [1,\infty)$, and that
\eqn{72}
$$
P(w_{\varepsilon};x,y)=\int_{\mathbb{R}^{n}}P(w;x-z,y-z)\eta_{\varepsilon}(z)\dz\qquad \mbox{for all} \ \ x,y\in \mathbb{R}^{n}, \ \ x\not=y.
$$
The following is the localized counterpart of Proposition \ref{p.1}.
\begin{lemma}\label{l.1}
Let $U\subset \mathbb{R}^{n}$ be an open subset, $\varepsilon\in (0,1)$, $V:=U+B_{2\varepsilon}$, and let $w\in L^{1}_{\loc}(\mathbb{R}^{n})$ be such that $w\in W^{s,p}(V)$.
\begin{itemize}
    \item If $sp\le n$ and $w\in L^{\infty}(V)$, then
    \eqn{1}
    $$
    \nr{Dw_{\varepsilon}}_{L^{\infty}(U+B_{\varepsilon})}\le c\varepsilon^{-1}\nr{w}_{L^{\infty}(V)}
    $$
    holds with $c\equiv c(n)$.
    \item If $sp>n$ and $[w]_{0,\gamma;V}<\infty$ for some $\gamma$ as in \eqref{58}, then
    \eqn{2}
    $$\nr{Dw_{\varepsilon}}_{L^{\infty}(U+B_{\varepsilon})}\le c\varepsilon^{\gamma-1}[w]_{0,\gamma;V}$$
    holds with $c\equiv c(n)$.
    \item In any case, with $\tx{N}_{\varepsilon}(\cdot)$ as in \eqref{61}, we have
    \eqn{3}
    $$
    \nr{Dw_{\varepsilon}}_{L^{p}(U+B_{\varepsilon})}^{p}\le c\varepsilon^{-p(1-s)}\tx{N}_{\varepsilon}(w;V)
    $$
    with $c\equiv c(n,p)$.
    \item Finally, under the respective assumptions above and with $\vartheta$ and $\tx{A}(\cdot)$ as in \eqref{13}, we have
    \eqn{73}
    $$
    \iint_{(U\times U)\cap \{\snr{x-y}<\varepsilon\}}\frac{\snr{w_{\varepsilon}(x)-w_{\varepsilon}(y)}^{q}}{\snr{x-y}^{n+tq}}\dx\dy\le c\varepsilon^{-\vartheta}\tx{A}(w;V)^{q-p}\tx{N}_{\varepsilon}(w;V)
    $$
    with $c\equiv c(n,p,q,t)$, and
    \eqn{74}
    $$
\frac{\snr{w_{\varepsilon}(x)-w_{\varepsilon}(y)}^{q}}{\snr{x-y}^{n+tq}}\le 2^{q-p}\varepsilon^{-\vartheta}\tx{A}(w;V)^{q-p}\, \frac{\snr{w_{\varepsilon}(x)-w_{\varepsilon}(y)}^{p}}{\snr{x-y}^{n+sp}}\qquad \mbox{whenever} \ \ x,y\in U, \ \snr{x-y}\ge \varepsilon.
    $$
    In particular, it holds that
  \eqn{4}
    $$
 [w_{\varepsilon}]_{t,q;U}^{q}\le c\varepsilon^{-\vartheta}\tx{A}(w;V)^{q-p}[w]_{s,p;V}^{p}
$$
    with $c\equiv c(n,p,q,t)$.
\end{itemize}
\end{lemma}
\begin{proof}
The proof is a rephrasing of the one of Proposition \ref{p.1}, and we confine ourselves to describing the relevant modifications. All in all, these amount to keeping track of the sets where the various quantities are evaluated. The starting point is again the identity in \eqref{66}, that now reads as
\eqn{75}
$$
Dw_{\varepsilon}(x)=\int_{B_{\varepsilon}}\left[w(x-z)-\ell\right]D\eta_{\varepsilon}(z)\dz\qquad \mbox{for all} \ \ x\in \mathbb{R}^{n}, \ \ell\in \mathbb{R}.
$$
If $x\in U+B_{\varepsilon}$ and $z\in B_{\varepsilon}$, then both $x$ and $x-z$ belong to $V$, and their distance is smaller than $\varepsilon$. Therefore, choosing $\ell=0$ and $\ell=w(x)$ in \eqref{75} yields \eqref{1} and \eqref{2}, respectively. The same choice $\ell=w(x)$, made this time for a.e. $x\in U+B_{\varepsilon}$, leads to
$$
\snr{Dw_{\varepsilon}(x)}^{p}\le c\varepsilon^{-p(1-s)}\int_{B_{\varepsilon}}\frac{\snr{w(x-z)-w(x)}^{p}}{\snr{z}^{n+sp}}\dz,
$$
with $c\equiv c(n,p)$, exactly as in the proof of \eqref{10}. Integrating over $U+B_{\varepsilon}$ and changing variables gives \eqref{3}, as the resulting domain of integration is contained in $(V\times V)\cap\{\snr{x-y}<\varepsilon\}$. Inequality \eqref{73} then follows from Lemma \ref{l.10}, applied to $v\equiv w_{\varepsilon}$, and from \eqref{1}-\eqref{3}. As for \eqref{74}, observe that if $x,y\in U$ and $z\in B_{\varepsilon}$, then $x-z,y-z\in V$, and therefore
$$
\snr{w_{\varepsilon}(x)-w_{\varepsilon}(y)}\le \int_{B_{\varepsilon}}\snr{w(x-z)-w(y-z)}\eta_{\varepsilon}(z)\dz\le \begin{cases}
    \displaystyle
    \ 2\nr{w}_{L^{\infty}(V)}\quad &\mbox{if} \ \ sp\le n\vspace{1.5mm}\\
    \displaystyle
    \ [w]_{0,\gamma;V}\snr{x-y}^{\gamma}\quad &\mbox{if} \ \ sp>n.
\end{cases}
$$
With this replacing \eqref{55}, the proof of \eqref{74} is the same as the one of \eqref{65}. Finally, \eqref{72} and Minkowski's integral inequality give $[w_{\varepsilon}]_{s,p;U}\le [w]_{s,p;V}$, and \eqref{4} follows by integrating \eqref{74} over $(U\times U)\cap \{\snr{x-y}\ge \varepsilon\}$, adding the resulting inequality to \eqref{73}, and using $\eqref{62}_{1}$.
\end{proof}
\noindent We conclude with the interior version of Proposition \ref{p.3}.
\begin{proposition}\label{p.4}
Let $\Omega'\Subset \Omega$ be an open subset, and let $v\in L^{\infty}(\mathbb{R}^{n})$ be such that $v\in W^{s,p}(\Omega)$ and $\mathcal{P}(v;\Omega)<\infty$. If $sp>n$, assume also that $v\in C^{0,\gamma}_{\loc}(\Omega)$ with $\gamma$ being as in \eqref{58}. If the number $\vartheta$ defined in \eqref{13} satisfies $\vartheta\le \alpha$, then $v_{\varepsilon}\in C^{\infty}(\mathbb{R}^{n})$, $\nr{v_{\varepsilon}}_{L^{\infty}(\mathbb{R}^{n})}\le \nr{v}_{L^{\infty}(\mathbb{R}^{n})}$, and
\eqn{76}
$$
\lim_{\varepsilon\to 0}\, \left[\nr{v_{\varepsilon}-v}_{W^{s,p}(\Omega')}+\mathcal{P}(v_{\varepsilon}-v;\Omega')\right]=0.
$$
\end{proposition}
\begin{proof}
The first two assertions are obvious, and we concentrate on \eqref{76}. We let
$$d:=\frac{1}{4}\min\left\{1,\dist(\Omega',\mathbb{R}^{n}\setminus \Omega)\right\},\qquad U:=\Omega'+B_{d},\qquad V:=\Omega'+B_{3d},$$
so that $\Omega'\subset U\subset V\Subset \Omega$, and take $\varepsilon\in (0,d)$, so that $U+B_{2\varepsilon}\subset V$. Note that $v\in W^{s,p}(V)$ and that the quantity $\tx{A}(v;V)$ defined in \eqref{13} is finite. Note also that both $\tx{A}(v;\cdot)$ and $\tx{N}_{\varepsilon}(v;\cdot)$ are nondecreasing with respect to set inclusion, so that the estimates of Lemma \ref{l.1} hold with the present choice of $U$ and $V$. We split
\eqn{77}
$$
\mathcal{C}_{\Omega'}\subset (U\times U)\cup \mathcal{E},\qquad \mathcal{E}:=\left\{(x,y)\in \mathbb{R}^{n}\times \mathbb{R}^{n} \, \colon \, \snr{x-y}\ge d \ \mbox{and either} \ x\in \Omega' \ \mbox{or} \ y\in \Omega'\right\}.
$$
Indeed, if $(x,y)\in \mathcal{C}_{\Omega'}\setminus (U\times U)$, then one of the two points belongs to $\Omega'$, the other one does not belong to $U$, and their distance is therefore not smaller than $d$.
\subsubsection*{Step 1: Long-range interactions} With $H(\cdot)$ as in \eqref{7}, on $\mathcal{E}$ we have
$$
H\left(x,y;(v_{\varepsilon}-v)(x),(v_{\varepsilon}-v)(y)\right)\le \frac{(4\nr{v}_{L^{\infty}(\mathbb{R}^{n})})^{p}}{\snr{x-y}^{n+sp}}+\nr{a}_{L^{\infty}(\mathbb{R}^{n}\times \mathbb{R}^{n})}\frac{(4\nr{v}_{L^{\infty}(\mathbb{R}^{n})})^{q}}{\snr{x-y}^{n+tq}}.
$$
The function on the right-hand side is independent of $\varepsilon$ and it is integrable on $\mathcal{E}$, as $\Omega'$ has finite measure and $\snr{x-y}\ge d$ on $\mathcal{E}$. Since $v_{\varepsilon}\to v$ a.e. in $\mathbb{R}^{n}$, Lebesgue's dominated convergence theorem gives
\eqn{78}
$$
\lim_{\varepsilon\to 0}\, \iint_{\mathcal{E}}H\left(x,y;(v_{\varepsilon}-v)(x),(v_{\varepsilon}-v)(y)\right)\dx\dy=0.
$$
\subsubsection*{Step 2: Short-range interactions} If $(x,y)\in U\times U$ and $z\in B_{\varepsilon}$, then $(x-z,y-z)\in V\times V$. By \eqref{72} we then have $P(v_{\varepsilon};\cdot)=(\mathds{1}_{V\times V}P(v;\cdot))_{\varepsilon}$ on $U\times U$, with the notation in \eqref{70}. As $\mathds{1}_{V\times V}P(v;\cdot)\in L^{p}(\mathbb{R}^{n}\times \mathbb{R}^{n})$, by \eqref{71} we infer that
\eqn{79}
$$
P(v_{\varepsilon};\cdot)\to P(v;\cdot) \ \ \mbox{in} \ \ L^{p}(U\times U)\qquad \mbox{and}\qquad \snr{P(v_{\varepsilon};\cdot)}^{p}\to \snr{P(v;\cdot)}^{p} \ \ \mbox{in} \ \ L^{1}(U\times U),
$$
where the second convergence follows from the first as in the proof of \eqref{57}. In the same way, as $v\mathds{1}_{V}\in L^{p}(\mathbb{R}^{n})$, we also get that $v_{\varepsilon}\to v$ strongly in $L^{p}(U)$. Next, we set $G:=\mathds{1}_{V\times V}\snr{Q(v;\cdot)}^{q}$, so that $G\in L^{1}(\mathbb{R}^{n}\times \mathbb{R}^{n})$ as $V\times V\subset \mathcal{C}_{\Omega}$ and $\mathcal{P}(v;\Omega)<\infty$, and consider the frozen coefficient $a_{{\rm i};\varepsilon}(x,y):=\inf_{z\in B_{\varepsilon}}a(x-z,y-z)$. This time $\eqref{0}_{2}$ implies that $a(x,y)\le a_{{\rm i};\varepsilon}(x,y)+2[a]_{0,\alpha;\mathbb{R}^{n}\times \mathbb{R}^{n}}\varepsilon^{\alpha}$ for all $x,y\in \mathbb{R}^{n}$. Arguing exactly as for \eqref{18}-\eqref{17}, that is, using Jensen's inequality, we obtain
$$
\snr{Q(v_{\varepsilon};x,y)}^{q}\le G_{\varepsilon}(x,y)+2[a]_{0,\alpha;\mathbb{R}^{n}\times \mathbb{R}^{n}}\varepsilon^{\alpha}\, \frac{\snr{v_{\varepsilon}(x)-v_{\varepsilon}(y)}^{q}}{\snr{x-y}^{n+tq}}\qquad \mbox{for all} \ \ (x,y)\in U\times U, \ x\not=y.
$$
We again split the last term according to whether $\snr{x-y}<\varepsilon$ or not, and use \eqref{74} in the second case. With $c_{*}:=2[a]_{0,\alpha;\mathbb{R}^{n}\times \mathbb{R}^{n}}$, this yields
$$
\begin{cases}
\displaystyle
\ \snr{Q(v_{\varepsilon};\cdot)}^{q}\le g_{\varepsilon}:=G_{\varepsilon}+g_{\varepsilon}^{{\rm near}}+g_{\varepsilon}^{{\rm off}}\qquad \mbox{on} \ \ U\times U\vspace{2.5mm}\\
\displaystyle
\ g_{\varepsilon}^{{\rm near}}(x,y):=c_{*}\varepsilon^{\alpha}\mathds{1}_{\{\snr{x-y}<\varepsilon\}}(x,y)\, \frac{\snr{v_{\varepsilon}(x)-v_{\varepsilon}(y)}^{q}}{\snr{x-y}^{n+tq}}\vspace{2.5mm}\\
\displaystyle
\ g_{\varepsilon}^{{\rm off}}(x,y):=2^{q-p}c_{*}\tx{A}(v;V)^{q-p}\varepsilon^{\alpha-\vartheta}\snr{P(v_{\varepsilon};x,y)}^{p}.
\end{cases}
$$
Now, $G_{\varepsilon}\to G$ strongly in $L^{1}(\mathbb{R}^{n}\times \mathbb{R}^{n})$ by \eqref{71}. Moreover, by \eqref{73}, it is
$$
\nr{g_{\varepsilon}^{{\rm near}}}_{L^{1}(U\times U)}\le c\varepsilon^{\alpha-\vartheta}\tx{A}(v;V)^{q-p}\tx{N}_{\varepsilon}(v;V),
$$
with $c\equiv c(\data)$, and the right-hand side vanishes as $\varepsilon\to 0$ by $\eqref{62}_{2}$ and $\vartheta\le \alpha$. Finally, $g_{\varepsilon}^{{\rm off}}$ converges strongly in $L^{1}(U\times U)$ by $\eqref{79}_{2}$, again because $\vartheta\le \alpha$. We conclude that $g_{\varepsilon}$ converges strongly in $L^{1}(U\times U)$. As $Q(v_{\varepsilon};\cdot)\to Q(v;\cdot)$ a.e., Lemma \ref{l.5} implies that $Q(v_{\varepsilon};\cdot)\to Q(v;\cdot)$ strongly in $L^{q}(U\times U)$.
\subsubsection*{Step 3: Conclusion} By \eqref{77}, the linearity of $P(\cdot)$ and $Q(\cdot)$, and \eqref{24}, we have
\begin{eqnarray*}
\mathcal{P}(v_{\varepsilon}-v;\Omega')&\le& \nr{P(v_{\varepsilon};\cdot)-P(v;\cdot)}_{L^{p}(U\times U)}^{p}+\nr{Q(v_{\varepsilon};\cdot)-Q(v;\cdot)}_{L^{q}(U\times U)}^{q}\nonumber \\
&&+\iint_{\mathcal{E}}H\left(x,y;(v_{\varepsilon}-v)(x),(v_{\varepsilon}-v)(y)\right)\dx\dy,
\end{eqnarray*}
and all the terms on the right-hand side vanish as $\varepsilon\to 0$ by \emph{Step 1} and \emph{Step 2}. The same steps give $\nr{v_{\varepsilon}-v}_{W^{s,p}(\Omega')}\le \nr{v_{\varepsilon}-v}_{L^{p}(U)}+\nr{P(v_{\varepsilon};\cdot)-P(v;\cdot)}_{L^{p}(U\times U)}\to 0$, and \eqref{76} is completely proved.
\end{proof}
\section{Proof of Theorems \ref{t.1}, \ref{t.2} and \ref{t.4}}\label{sec.proofs}
\subsection{Proof of Theorem \ref{t.1}} Let $w\in \mathcal{D}^{s,p}(u_{0};B_{1},B_{2})$ be such that $\mathcal{P}(w;B_{2})<\infty$. For the ease of the reader we split the proof in three steps.
\subsubsection*{Step 1: Reduction to zero boundary datum} Let $\ti{w}:=w-u_{0}$. By the very definition in \eqref{35} it is $\ti{w}=0$ a.e. in $\mathbb{R}^{n}\setminus B_{1}$. By $\eqref{34}_{1}$ the map $u_{0}$ is bounded and Lipschitz continuous on $B_{2}$, therefore $u_{0}\in W^{s,p}(B_{2})$. It follows that $\ti{w}\in W^{s,p}(B_{2})$ and Lemma \ref{l.4} gives $\ti{w}\in W^{s,p}(\mathbb{R}^{n})$. Moreover, by \eqref{27}, \eqref{25} and $\eqref{34}_{2}$, we have
\eqn{80}
$$
\mathcal{P}(\ti{w};\mathbb{R}^{n})=\mathcal{P}(w-u_{0};B_{2})\le 2^{q-1}\left[\mathcal{P}(w;B_{2})+\mathcal{P}(u_{0};B_{2})\right]<\infty.
$$
\subsubsection*{Step 2: Truncation} For $k\in \mathbb{N}$ we define $\ti{w}_{k}:=T_{k}^{f}(\ti{w})$ as the truncation of $\ti{w}$ relative to the function $f$, in the sense of Definition \ref{d.1}, where
$$
f(\lambda):=\begin{cases}
\displaystyle
\ \snr{\lambda}\quad &\mbox{if} \ \ sp\le n\vspace{1.5mm}\\
\displaystyle
\ W(\lambda) \quad &\mbox{if} \ \ sp>n,
\end{cases}
$$
and $W$ is the function defined in \eqref{50}, with $\ti{w}$ in place of $w$ and $\Omega\equiv \mathbb{R}^{n}$. Recall that, in the case $sp>n$, $\ti{w}$ is continuous on $\mathbb{R}^{n}$ by Lemma \ref{l.4}. In both cases $f$ is finite a.e., see \eqref{similare}, therefore Lemma \ref{l.8} and \eqref{80} give that $\ti{w}_{k}\in W^{s,p}(\mathbb{R}^{n})$, $\mathcal{P}(\ti{w}_{k};\mathbb{R}^{n})<\infty$ and
\eqn{81}
$$
\lim_{k\to \infty}\, \left[\nr{\ti{w}_{k}-\ti{w}}_{W^{s,p}(\mathbb{R}^{n})}+\mathcal{P}(\ti{w}_{k}-\ti{w};\mathbb{R}^{n})\right]=0.
$$
Moreover, $\ti{w}_{k}=0$ a.e. in $\mathbb{R}^{n}\setminus B_{1}$ by $\eqref{47}_{1}$. When $sp\le n$, by \eqref{46} we have $\nr{\ti{w}_{k}}_{L^{\infty}(\mathbb{R}^{n})}\le k$. When $sp>n$, Proposition \ref{p.2} gives that $[\ti{w}_{k}]_{0,\gamma_{*};\mathbb{R}^{n}}\le ck^{1/(p-1)}$, with $c\equiv c(n,s,p)$; as $\ti{w}_{k}$ vanishes outside $B_{1}$, it is also bounded, and therefore $\ti{w}_{k}\in C^{0,\gamma_{*}}(\mathbb{R}^{n})$.
\subsubsection*{Step 3: Smoothing and conclusion} By \emph{Step 2}, for every fixed $k\in \mathbb{N}$ the map $\ti{w}_{k}$ satisfies the assumptions of Proposition \ref{p.3}, with the choice $\gamma=\gamma_{*}$ when $sp>n$. With such a choice, the condition $\vartheta\le \alpha$ is satisfied by \eqref{60}, that is, by \eqref{5}. By \eqref{8} we can therefore find $\varepsilon_{k}\in (0,2^{-10})$ such that the map $\ti{v}_{k}:=\underline{\ti{w}_{k}}^{\varepsilon_{k}}$, defined according to \eqref{12}, satisfies $\ti{v}_{k}\in C^{\infty}_{0}(B_{1})$ and
\eqn{82}
$$
\nr{\ti{v}_{k}-\ti{w}_{k}}_{W^{s,p}(\mathbb{R}^{n})}+\mathcal{P}(\ti{v}_{k}-\ti{w}_{k};\mathbb{R}^{n})\le \frac{1}{k}.
$$
We finally set $w_{k}:=u_{0}+\ti{v}_{k}$. Then $w_{k}-u_{0}\in C^{\infty}_{0}(B_{1})$, and therefore $w_{k}\in \mathcal{D}^{\infty}(u_{0};B_{1},B_{2})$ by $\eqref{34}_{1}$. Moreover, it is $w_{k}-w=(\ti{v}_{k}-\ti{w}_{k})+(\ti{w}_{k}-\ti{w})$, so that \eqref{27}, \eqref{25}, \eqref{82} and \eqref{81} give
$$
\mathcal{P}(w_{k}-w;B_{2})\le \mathcal{P}(w_{k}-w;\mathbb{R}^{n})\le 2^{q-1}\left[\frac{1}{k}+\mathcal{P}(\ti{w}_{k}-\ti{w};\mathbb{R}^{n})\right]\to 0
$$
and, similarly, $\nr{w_{k}-w}_{W^{s,p}(B_{2})}\le 1/k+\nr{\ti{w}_{k}-\ti{w}}_{W^{s,p}(\mathbb{R}^{n})}\to 0$. This is \eqref{36}, and $\mathcal{P}(w_{k};B_{2})\to \mathcal{P}(w;B_{2})$ follows from \eqref{26}. It remains to prove \eqref{37}. The inequality ``$\le$'' is trivial, as 
$$\mathcal{D}^{\infty}(u_{0};B_{1},B_{2})\subset \mathcal{D}^{s,p}(u_{0};B_{1},B_{2}).$$
As for the opposite one, what we have just proved implies that
$$
\inf_{v\in \mathcal{D}^{\infty}(u_{0};B_{1},B_{2})}\mathcal{P}(v;B_{2})\le \lim_{k\to \infty}\, \mathcal{P}(w_{k};B_{2})=\mathcal{P}(w;B_{2})
$$
holds whenever $w\in \mathcal{D}^{s,p}(u_{0};B_{1},B_{2})$ has finite energy, and it is then sufficient to take the infimum with respect to all such maps $w$. The proof is complete.
\subsection{Minimizers, density, and more general domains} As a consequence of Theorem \ref{t.1}, minimizers can be reached, in energy, by smooth maps sharing the same boundary datum.
\begin{corollary}\label{c.1}
Under the assumptions of Theorem \ref{t.1}, there exists a unique $u\in \mathcal{D}^{s,p}(u_{0};B_{1},B_{2})$ such that
\eqn{14}
$$
\mathcal{P}(u;B_{2})=\min_{w\in \mathcal{D}^{s,p}(u_{0};B_{1},B_{2})}\mathcal{P}(w;B_{2}),
$$
and there exists a sequence $\{u_{k}\}_{k\in \mathbb{N}}\subset \mathcal{D}^{\infty}(u_{0};B_{1},B_{2})$ such that $u_{k}\to u$ strongly in $W^{s,p}(B_{2})$, $\mathcal{P}(u_{k}-u;B_{2})\to 0$, and $\mathcal{P}(u_{k};B_{2})\to \mathcal{P}(u;B_{2})$.
\end{corollary}
\begin{proof}
Once the existence of $u$ is established, the second part of the statement follows from Theorem \ref{t.1}, as $\mathcal{P}(u;B_{2})\le \mathcal{P}(u_{0};B_{2})<\infty$. Existence and uniqueness follow in turn by direct methods and strict convexity, and \eqref{5} plays no role here. Indeed, let $\{w_{j}\}_{j\in \mathbb{N}}\subset \mathcal{D}^{s,p}(u_{0};B_{1},B_{2})$ be a minimizing sequence, so that we can assume that $\mathcal{P}(w_{j};B_{2})\le \mathcal{P}(u_{0};B_{2})+1$ for every $j\in \mathbb{N}$. Then $[w_{j}-u_{0}]_{s,p;B_{2}}\le [w_{j}]_{s,p;B_{2}}+[u_{0}]_{s,p;B_{2}}$ is bounded with respect to $j$. Since $w_{j}-u_{0}=0$ a.e. in $\mathbb{R}^{n}\setminus B_{1}$, Lemma \ref{l.4} implies that $\{w_{j}-u_{0}\}$ is bounded in $W^{s,p}(B_{2})$. By the compactness of the embedding of $W^{s,p}(B_{2})$ into $L^{p}(B_{2})$, see \cite[Theorem 7.1]{dpv12}, up to a not relabelled subsequence we have that $w_{j}-u_{0}$ converges a.e. in $B_{2}$ to some $\ti{u}$, with $\ti{u}=0$ a.e. in $B_{2}\setminus B_{1}$. We extend $\ti{u}$ to zero outside $B_{2}$ and set $u:=u_{0}+\ti{u}$, so that $w_{j}\to u$ a.e. in $\mathbb{R}^{n}$ and $u=u_{0}$ a.e. in $\mathbb{R}^{n}\setminus B_{1}$. Fatou's lemma then gives
$$
\nr{u-u_{0}}_{L^{p}(B_{2})}+[u]_{s,p;B_{2}}<\infty\qquad \mbox{and}\qquad \mathcal{P}(u;B_{2})\le \liminf_{j\to \infty}\, \mathcal{P}(w_{j};B_{2}),
$$
that is, $u\in \mathcal{D}^{s,p}(u_{0};B_{1},B_{2})$ and \eqref{14} holds. As for uniqueness, if $u_{1},u_{2}$ both satisfy \eqref{14} and $u_{1}\not= u_{2}$ on a set of positive measure, which is necessarily contained in $B_{1}$, then $u_{1}(x)-u_{1}(y)\not=u_{2}(x)-u_{2}(y)$ holds for $(x,y)$ belonging to a subset of $B_{1}\times (B_{2}\setminus B_{1})\subset \mathcal{C}_{B_{2}}$ with positive measure. By the strict convexity of $\tau\mapsto \snr{\tau}^{p}$ we then get $\mathcal{P}((u_{1}+u_{2})/2;B_{2})<\mathcal{P}(u_{1};B_{2})/2+\mathcal{P}(u_{2};B_{2})/2$, against the minimality of $u_{1}$ and $u_{2}$, since $(u_{1}+u_{2})/2\in \mathcal{D}^{s,p}(u_{0};B_{1},B_{2})$.
\end{proof}
\begin{remark}[Density of smooth maps]\label{r.4}
\emph{Step 2} and \emph{Step 3} in the proof of Theorem \ref{t.1} only use that $\ti{w}\in W^{s,p}(\mathbb{R}^{n})$ vanishes a.e. outside $B_{1}$ and that $\mathcal{P}(\ti{w};\mathbb{R}^{n})<\infty$. Therefore, under assumptions $\eqref{0}_{2}$ and \eqref{5}, we have actually proved that for every such map there exists a sequence $\{\ti{v}_{k}\}_{k\in \mathbb{N}}\subset C^{\infty}_{0}(B_{1})$ such that
$$
\lim_{k\to \infty}\, \left[\nr{\ti{v}_{k}-\ti{w}}_{W^{s,p}(\mathbb{R}^{n})}+\mathcal{P}(\ti{v}_{k}-\ti{w};\mathbb{R}^{n})\right]=0.
$$
In other words, $C^{\infty}_{0}(B_{1})$ is dense, in energy, in the space of all finite energy maps vanishing outside $B_{1}$. No boundary datum is involved in this statement, and the smoothness of $u_{0}$ required in $\eqref{34}_{1}$ only serves to guarantee that the competitors $u_{0}+\ti{v}_{k}$ belong to $\mathcal{D}^{\infty}(u_{0};B_{1},B_{2})$. In particular, arguing exactly as in the proof of Theorem \ref{t.1}, we see that
$$
\inf_{w\in \mathcal{D}^{s,p}(u_{0};B_{1},B_{2})}\mathcal{P}(w;B_{2})=\inf_{\varphi\in C^{\infty}_{0}(B_{1})}\mathcal{P}(u_{0}+\varphi;B_{2})
$$
holds whenever $u_{0}\colon \mathbb{R}^{n}\to \mathbb{R}$ is a measurable map such that $u_{0}\in W^{s,p}(B_{2})$ and $\mathcal{P}(u_{0};B_{2})<\infty$. This is the formulation of the absence of Lavrentiev phenomenon which is closest to the one adopted in \cite{bal23}.
\end{remark}
\begin{remark}[More general domains]\label{r.3}
For simplicity, we stated Theorem \ref{t.1} on the unit ball centered at the origin. By scaling and translation the same result holds on all balls. More in general, the arguments developed above apply when $B_{1}$ is replaced by a bounded open subset $\Omega\subset \mathbb{R}^{n}$ which is star-shaped with respect to all the points of a ball $B_{r}(x_{0})\subset \Omega$, and $B_{2}$ is replaced by any open subset $\Omega'$ such that $\Omega\Subset \Omega'$, cf. \cite[Section 6.2]{bgs22}. When $\Omega'$ is unbounded, we further assume that
$u_{0}\in L^{p}(\Omega')$, so that the finiteness of $\mathcal{P}(u_{0};\Omega')$ entails $u_{0}\in W^{s,p}(\Omega')$ and the corresponding Dirichlet classes are nonempty. Indeed, assuming without loss of generality that $x_{0}=0$, such a set $\Omega$ satisfies
$$
\lambda\bar{\Omega}+(1-\lambda)B_{r}\subset \Omega\qquad \mbox{for every} \ \ \lambda\in (0,1).
$$
Therefore, if we replace the definition of $x_{\varepsilon}$ in \eqref{12} by $x_{\varepsilon}:=x/(1-2\varepsilon/r)$, for $\varepsilon$ small enough, then the support of $\underline{w}^{\varepsilon}$ is contained in $(1-2\varepsilon/r)\bar{\Omega}+\bar{B}_{\varepsilon}\Subset \Omega$ whenever $w$ vanishes a.e. outside $\Omega$. This is the only point where the geometry of the domain plays a role. The rest of the arguments remains unchanged, up to replacing $B_{2}$, in the proof of Proposition \ref{p.3}, by a bounded open set containing the closure of $\Omega$, and to the fact that the constants involved now depend also on $r$, on the diameter of $\Omega$ and on $\dist(\Omega,\mathbb{R}^{n}\setminus \Omega')$. In particular, Theorem \ref{t.1} and Remark \ref{r.4} hold on cubes, that are the domains considered in \cite{bal23}.
\end{remark}

\begin{remark}[Optimality of $\gamma_{*}$]\label{r.5}
The optimality of the exponent $\gamma_{*}$ in Theorem \ref{t.3} follows from a scaling argument. Indeed, assume that, for some $\gamma\in (\gamma_{*},1]$, the two estimates in \eqref{20.2} hold with $\gamma_{*}$ replaced by $\gamma$ and with $c$ independent of $w$ and $k$. Fix $\varphi\in C^{\infty}_{0}(B_{1})$ such that $0\le\varphi\le 1$ and $\varphi(0)=1$. For $r\in (0,1)$ we set $w(x):=\varphi(x/r)$, so that $\osc_{B_{r}}w=1$ and, by a change of variables,
$$
[w]_{s,p;\mathbb{R}^{n}}^{p}=\iint_{\mathbb{R}^{n}\times\mathbb{R}^{n}}\frac{\snr{\varphi(x/r)-\varphi(y/r)}^{p}}{\snr{x-y}^{n+sp}}\dx\dy
=r^{n-sp}[\varphi]_{s,p;\mathbb{R}^{n}}^{p}.
$$
Taking $k:=4[w]_{s,p;\mathbb{R}^{n}}^{p}$, the first inequality in \eqref{20.2} gives $\nr{w_{k}-w}_{L^{\infty}(\mathbb{R}^{n})}\le 1/4$ and therefore
$$
\osc_{B_{r}}w_{k}\ge \osc_{B_{r}}w-2\nr{w_{k}-w}_{L^{\infty}(\mathbb{R}^{n})}\ge \frac{1}{2}.
$$
On the other hand, by the assumed H\"older estimate and \eqref{20.1}, we have
$$
\frac{1}{2}\le \osc_{B_{r}}w_{k}\le (2r)^{\gamma}[w_{k}]_{0,\gamma;\mathbb{R}^{n}}\le cr^{\gamma}k^{1/(p-1)}
\le c[\varphi]_{s,p;\mathbb{R}^{n}}^{p/(p-1)}r^{\gamma-\gamma_{*}},
$$
which is a contradiction upon letting $r\to 0$, as $\gamma>\gamma_{*}$.
\end{remark}

\subsection{Proof of Theorem \ref{t.2}} Let $\Omega'\Subset \Omega$ be an open subset. The proof goes in four steps.
\subsubsection*{Step 1: Reduction to bounded maps} For $i\in \mathbb{N}$ let $w^{i}:=\max\{-i,\min\{w,i\}\}$ be the standard truncation of $w$ at level $i$. By \eqref{46}, this is the truncation of $w$ relative to the function $\lambda\mapsto \snr{\lambda}$, at level $i$, in the sense of Definition \ref{d.1}. Lemma \ref{l.8} then gives that $w^{i}\in W^{s,p}(\Omega)\cap L^{\infty}(\mathbb{R}^{n})$, $\mathcal{P}(w^{i};\Omega)\le \mathcal{P}(w;\Omega)<\infty$ and
\eqn{83}
$$
\lim_{i\to \infty}\, \left[\nr{w^{i}-w}_{W^{s,p}(\Omega)}+\mathcal{P}(w^{i}-w;\Omega)\right]=0.
$$
\subsubsection*{Step 2: H\"older truncation} If $sp\le n$, we simply set $w^{i,k}:=w^{i}$ for all $i,k\in \mathbb{N}$. If $sp>n$, for every fixed $i\in \mathbb{N}$ we apply Proposition \ref{p.2} to $w^{i}$, and denote by $\{w^{i,k}\}_{k\in \mathbb{N}}$ the resulting sequence of relative truncations. Thus $w^{i,k}\in W^{s,p}(\Omega)\cap C^{0,\gamma_{*}}_{\loc}(\Omega)$, $\snr{w^{i,k}}\le \snr{w^{i}}\le i$ in $\mathbb{R}^{n}$, $\mathcal{P}(w^{i,k};\Omega)\le \mathcal{P}(w^{i};\Omega)<\infty$ and
\eqn{84}
$$
\lim_{k\to \infty}\, \left[\nr{w^{i,k}-w^{i}}_{W^{s,p}(\Omega)}+\mathcal{P}(w^{i,k}-w^{i};\Omega)\right]=0.
$$
\subsubsection*{Step 3: Smoothing} For all $i,k\in \mathbb{N}$, the map $w^{i,k}$ satisfies the assumptions of Proposition \ref{p.4}, with the choice $\gamma=\gamma_{*}$ when $sp>n$, and with this choice the condition $\vartheta\le \alpha$ is satisfied by \eqref{60}. With $(w^{i,k})_{\varepsilon}:=w^{i,k}*\eta_{\varepsilon}$, it follows that $(w^{i,k})_{\varepsilon}\in C^{\infty}(\mathbb{R}^{n})\cap L^{\infty}(\mathbb{R}^{n})$ and that
\eqn{85}
$$
\lim_{\varepsilon\to 0}\, \left[\nr{(w^{i,k})_{\varepsilon}-w^{i,k}}_{W^{s,p}(\Omega')}+\mathcal{P}((w^{i,k})_{\varepsilon}-w^{i,k};\Omega')\right]=0.
$$
\subsubsection*{Step 4: Diagonal argument} For every $j\in \mathbb{N}$, by \eqref{83} we first select $i_{j}\in \mathbb{N}$ such that the quantity in square brackets in \eqref{83} does not exceed $1/j$ for $i=i_{j}$. Then, by \eqref{84}, we select $k_{j}\in \mathbb{N}$ such that the quantity in square brackets in \eqref{84} does not exceed $1/j$ for $i=i_{j}$ and $k=k_{j}$. Finally, by \eqref{85}, we select $\varepsilon_{j}>0$ such that the quantity in square brackets in \eqref{85} does not exceed $1/j$ for $i=i_{j}$, $k=k_{j}$ and $\varepsilon=\varepsilon_{j}$. Setting $w_{j}:=(w^{i_{j},k_{j}})_{\varepsilon_{j}}\in C^{\infty}(\mathbb{R}^{n})\cap L^{\infty}(\mathbb{R}^{n})$ and using \eqref{25} twice and \eqref{27}, we conclude with
$$
\nr{w_{j}-w}_{W^{s,p}(\Omega')}\le \frac{3}{j}\qquad \mbox{and}\qquad \mathcal{P}(w_{j}-w;\Omega')\le \frac{3\cdot 4^{q-1}}{j}.
$$
This proves \eqref{38}, and $\mathcal{P}(w_{j};\Omega')\to \mathcal{P}(w;\Omega')$ follows from \eqref{26} and \eqref{27}. The proof is complete.

\subsection{Proof of Theorem \ref{t.4}}

Let $v$ be such that
$$
v\in W^{s,p}(\mathbb{R}^{n}),\qquad v=0\ \mbox{a.e. in }\mathbb{R}^{n}\setminus B_{1},\qquad \mathcal{P}(v;B_{1})<\infty.
$$
Since $u$ is a minimizer of $\eqref{0}_{1}$, it satisfies the Euler-Lagrange equation
\begin{align}\label{eq:ff}
0={}&p\iint_{\mathcal{C}_{B_{1}}}\snr{P(u;x,y)}^{p-2}P(u;x,y)P(v;x,y)\dx\dy\notag \\
&+q\iint_{\mathcal{C}_{B_{1}}}\snr{Q(u;x,y)}^{q-2}Q(u;x,y)Q(v;x,y)\dx\dy,
\end{align}

Let $\Omega\Subset B_{1}$ be an open subset and let $W$ be the function in \eqref{50} corresponding to $u$. Let $\varphi\in C^{\infty}_{0}(B_{1})$ be such that $0\le\varphi\le 1$ and $\varphi=1$ on $\Omega$. Following the proof of \cite[Proposition 5.1]{ho26}, for $\lambda\in\mathbb{R}$ and $\varepsilon>0$ we take
$$
w:=\min\left\{1,\max\left\{0,\frac{u-\lambda}{\varepsilon}\right\}\right\},\qquad \quad v:=\varphi w.
$$
Observe that
$$
P(v;x,y)=\varphi(x)P(w;x,y)+w(y)P(\varphi;x,y),\qquad
\snr{P(w;x,y)}\le \frac{\snr{P(u;x,y)}}{\varepsilon},
$$
and similarly for $Q(\cdot)$. As $0\le w\le 1$ and $\mathcal{P}(\varphi;B_{1})<\infty$, this gives $v\in W^{s,p}(\mathbb{R}^{n})$ and $\mathcal{P}(v;B_{1})<\infty$. Moreover, by the monotonicity of the truncation,
$$
P(u;x,y)P(w;x,y)\ge 0\qquad \mbox{and}\qquad Q(u;x,y)Q(w;x,y)\ge 0.
$$
Using $v=\varphi w$ in \eqref{eq:ff} we therefore obtain
$$
\begin{aligned}
&p\iint_{\mathcal{C}_{B_{1}}}\varphi(x)\snr{P(u;x,y)}^{p-1}\snr{P(w;x,y)}\dx\dy\\
&\quad +q\iint_{\mathcal{C}_{B_{1}}}\varphi(x)\snr{Q(u;x,y)}^{q-1}\snr{Q(w;x,y)}\dx\dy\\
&\qquad =-p\iint_{\mathcal{C}_{B_{1}}}w(y)\snr{P(u;x,y)}^{p-2}P(u;x,y)P(\varphi;x,y)\dx\dy\\
&\qquad\quad -q\iint_{\mathcal{C}_{B_{1}}}w(y)\snr{Q(u;x,y)}^{q-2}Q(u;x,y)Q(\varphi;x,y)\dx\dy.
\end{aligned}
$$
Both integrands on the left-hand side are nonnegative. Keeping only the first integral over $\Omega\times\Omega$, where $\varphi(x)=1$, and using $0\le w(y)\le 1$ on the right-hand side, we find
$$
\begin{aligned}
&p\iint_{\Omega\times\Omega}
\frac{\snr{u(x)-u(y)}^{p-1}\snr{w(x)-w(y)}}{\snr{x-y}^{n+sp}}\dx\dy\\
&\qquad\le p\iint_{\mathcal{C}_{B_{1}}}\snr{P(u;x,y)}^{p-1}\snr{P(\varphi;x,y)}\dx\dy\\
&\qquad\quad +q\iint_{\mathcal{C}_{B_{1}}}\snr{Q(u;x,y)}^{q-1}\snr{Q(\varphi;x,y)}\dx\dy.
\end{aligned}
$$
On the other hand, by the definition of $w$,
$$
\mathds{1}_{I_{u}(x,y)}(\lambda)\le\liminf_{\varepsilon\to 0}\snr{w(x)-w(y)},
$$
so that, recalling \eqref{50} and \eqref{24}, by Fatou's lemma and H\"older's inequality we obtain
\eqn{eq.level.bound}
$$
p\sup_{\lambda\in\mathbb{R}}W(\lambda)\le p\,\mathcal{P}(u;B_{1})^{(p-1)/p}\mathcal{P}(\varphi;B_{1})^{1/p}+q\,\mathcal{P}(u;B_{1})^{(q-1)/q}\mathcal{P}(\varphi;B_{1})^{1/q}.
$$
Notice that, up to this point, we have not used the assumption $sp>n$. Finally, we take $k>\sup_{\mathbb{R}}W$. By \eqref{45} and \eqref{0.6} we have
$$
T_{k}^{W}(u)=u\qquad \mbox{and hence}\qquad
\osc_{B_{\rr}(x_{0})}u\le ck^{1/(p-1)}\rr^{\gamma_{*}}
\quad \mbox{whenever} \ \ B_{\rr}(x_{0})\Subset\Omega.
$$
Therefore, $u\in C^{0,\gamma_{*}}_{\loc}(B_{1})$ since $\Omega\Subset B_{1}$ is arbitrary. Taking now $\Omega=B_{3/4}$ and $\nr{D\varphi}_{L^{\infty}(\mathbb{R}^{n})}\le c(n)$, we have 
\[
\begin{aligned}
\mathcal P(\varphi;B_1)
&\le [\varphi]_{s,p;\mathbb R^n}^{p}
+\|a\|_{L^\infty}[\varphi]_{t,q;\mathbb R^n}^{q}\\
&\le c(n,s,t,p,q)(1+\|a\|_{L^\infty}).
\end{aligned}
\]
For $x,y\in B_{1/2}$, $x\ne y$, we apply the oscillation estimate to $B_{2\snr{x-y}}(x)$ if $\snr{x-y}<1/8$ and to $B_{1/2}$ otherwise. Letting $k\downarrow\sup_{\mathbb{R}}W$ and using \eqref{eq.level.bound}, we conclude with
$$
[u]_{0,\gamma_{*};B_{1/2}}^{p-1}\le c\sup_{\mathbb{R}}W\le c\left[\mathcal{P}(u;B_{1})^{(p-1)/p}+\mathcal{P}(u;B_{1})^{(q-1)/q}\right].
$$
The proof is complete.

\end{document}